\documentclass[11pt]{article}
\usepackage[utf8]{inputenc}
\usepackage[T1]{fontenc}

\usepackage[top=1in, bottom=1in, left=1.25in, right=1.25in]{geometry}

\usepackage{amsmath,amssymb,amsthm,amsfonts,mathtools}  
\usepackage{color}
\usepackage{multirow}
\usepackage[absolute,overlay]{textpos}

\usepackage[sort,compress]{cite}
\usepackage{graphicx}
\usepackage{ragged2e}
\usepackage{tabto}

\usepackage{lmodern}

\usepackage[sf,bf,medium]{titlesec}
\usepackage{setspace}
\usepackage{bm}

\usepackage{pgfplots}
\pgfplotsset{compat=1.18} 

\usepackage[font=footnotesize]{caption}
\usepackage[font=footnotesize]{subcaption}

\usepackage{booktabs}
\usepackage{siunitx}
\usepackage{isomath}

\usepackage[plainpages=false, colorlinks=true, citecolor=blue, filecolor=blue,     
linkcolor=blue, urlcolor=blue]{hyperref}
\usepackage{cleveref}
\usepackage{enumitem}

\usepackage{placeins}
\makeatletter
\AtBeginDocument{%
  \expandafter\renewcommand\expandafter\subsection\expandafter
    {\expandafter\@fb@secFB\subsection}%
  \newcommand\@fb@secFB{\FloatBarrier
    \gdef\@fb@afterHHook{\@fb@topbarrier \gdef\@fb@afterHHook{}}}%
  \g@addto@macro\@afterheading{\@fb@afterHHook}%
  \gdef\@fb@afterHHook{}%
}
\makeatother

\usepackage{float}
\usepackage{color,graphicx,epsfig,fancyhdr}

\usepackage[T1]{fontenc}
\usepackage{comment}
\usepackage{commath}
\usepackage{bbm}
\usepackage{listings}
\usepackage{mathrsfs}

\usepackage{aliascnt}   

\newtheorem{theorem}{Theorem}[section]
\newcommand\sharedtheorem[2]{%
  \newaliascnt{#1}{theorem}\newtheorem{#1}[#1]{#2}\aliascntresetthe{#1}}
\sharedtheorem{lemma}{Lemma}
\sharedtheorem{proposition}{Proposition}
\sharedtheorem{corollary}{Corollary}
\sharedtheorem{remark}{Remark}

\numberwithin{theorem}{section}
\numberwithin{equation}{section}
\numberwithin{property}{section}

\newcommand{\Ione}{\mathcal{I}_\mathrm{DSM\text{-}1}}
\newcommand{\Itwo}{\mathcal{I}_\mathrm{DSM\text{-}2}}

\DeclareSymbolFont{matha}{OML}{txmi}{m}{it}
\DeclareMathSymbol{\varv}{\mathord}{matha}{118}
\newcommand{\dis}{\operatorname{dist}}
\newcommand{\dd}{\mathrm{d}}
\newcommand{\calD}{\mathcal{D}}
\newcommand{\calF}{\mathcal{F}}
\newcommand{\calG}{\mathcal{G}}
\newcommand{\calH}{\mathcal{H}}
\newcommand{\calI}{\mathcal{I}}

\title{
A Comparison of Sampling Methods for Inverse Biharmonic Scattering by Free Plate Cavities from Far-Field Data}
\author{
Carlos Borges\thanks{Dr. Yvette Kanouff School of Data, Mathematical, and Statistical Sciences, University of Central Florida, Orlando, FL 32816 \textit{Email:Carlos.Borges@ucf.edu} }
\and  
Rafael Ceja-Ayala\thanks{School of Mathematical and Statistical Sciences, Arizona State University, Tempe, AZ 85287 \textit{Email:rcejaaya@asu.edu} }
\and
Peter Nekrasov\thanks{Flatiron Institute, New York, NY 10010 \textit{Email:pnekrasov@flatironinstitute.org} }
\and Angela Wang\thanks{Committee on Computational and Applied Mathematics, University of Chicago, Chicago, IL 60637 \textit{Email:aawang@uchicago.edu} }}

\begin{document}

\maketitle

\begin{abstract}
We consider the inverse problem of reconstructing a cavity in a thin elastic plate with free plate boundary conditions from far-field measurements of flexural waves, which are governed by the biharmonic wave equation. We study three qualitative methods: the linear sampling method (LSM), the direct sampling method (DSM), and the factorization method (FM). We prove far-field reciprocity for the free plate, show that the regularized LSM densities blow up outside the cavity, derive decay bounds for two DSM indicators away from the cavity, and adapt the factorization method of Zhu, Ge and Wu to our framework, extending it, under a well-posedness assumption, to Poisson's ratios $\nu\in(-1,1/2]$. Using high-order boundary integral solvers for the free plate, we provide, to our knowledge, the first numerical comparison of the LSM, DSM and FM for free plate cavities with far-field data, examining the effects of wavenumber, noise, Poisson's ratio, multiple obstacles, and the plate boundary condition. All methods locate the cavities of the free plates and recover their overall shape.
\end{abstract}

\noindent \textbf{Keywords:} Biharmonic scattering, flexural waves, free plates, reciprocity relations, Kirchhoff--Love plate theory, inverse problems.\\


\section{Introduction}

The propagation of flexural waves in thin elastic plates is commonly modeled by the biharmonic equation arising from the classical Kirchhoff--Love plate theory. In engineering, such models are used to analyze resonances in bridges and large-scale structures~\cite{drabek2003nonlinear, PhysRevB.73.064301, lindsay2018boundary, lindsay2015transition} and to support nondestructive testing of aerospace composites~\cite{memmolo2018guided}. They are also used in the development of wave-control devices such as platonic crystals and elastic metamaterials~\cite{elasticcloak, farhat2012broadband, farhat2009cloaking, gao2018theoretical}, topological elastic waveguides~\cite{ganti2020topological,mousavi2015topologically}, and acoustic ``black holes''~\cite{pelat2020acoustic}. In geophysics, biharmonic models have been used in the study of ice-shelf flexure and ice--ocean interactions~\cite{nekrasov2023ocean, askham2025surface, askham2025integral, nekrasov2025boundary}. In many of these applications, the presence of defects, voids, inclusions, or other structural anomalies can significantly alter wave propagation, motivating the development of reliable inverse scattering techniques for their detection and characterization.

Inverse obstacle scattering seeks to determine unknown scatterers from measurements of scattered wave fields. For second-order wave equations, such as the Helmholtz and Maxwell equations, a vast literature has been developed on both uniqueness theory and computational reconstruction methods \cite{coltonkress,cakoni2006qualitative,kirschgrinberg2008}. In particular, qualitative reconstruction techniques, including the linear sampling method (LSM), factorization method (FM), and direct sampling method (DSM), have become popular due to their ability to recover geometric information about unknown objects without requiring iterative optimization procedures or a priori parameterizations of the scatterer. By contrast, inverse scattering problems for biharmonic operators remain less developed, owing to the fourth-order equation and the variety of physically relevant boundary conditions. Previous work has addressed the recovery of potentials and their uniqueness and stability~\cite{logestimates,ikehata1991special,krupchyk2012determining,yang2014determining,liu2024stability,inversebackscattering,firstorderper,partialdatainverse}, passive imaging with unknown sources~\cite{passivemeasure,    chang2024analysis}, and the reconstruction of clamped cavities~\cite{HLL-biharmonic,harris2026sampling,guo2024direct,optiforinversebiha}, simply supported plates~\cite{borges2026supported}, and clamped and free cavities from near-field data~\cite{bourgeois2020linear}, factorization and
monotonicity methods for clamped and free cavities~\cite{zhu2026factorization}, as well as direct imaging by reverse time migration for all standard boundary conditions~\cite{zhu2025direct}.

We consider an infinite Kirchhoff--Love plate containing an unknown cavity with a free boundary, and aim to recover its location and shape from the far-field patterns of incident plane waves. The cavity is a bounded open set $D\subset\mathbb{R}^2$ with a smooth boundary $\partial D$ and connected complement $\mathbb R^2\setminus\overline D$, and the flexural motion of the surrounding plate is described by its vertical displacement $u$, which solves
\begin{equation}
\begin{cases}
    \Delta^2 u - k^4 u = 0, & \text{in } \mathbb{R}^2 \setminus \overline{D}, \\
   M[u] = 0, & \text{on } \partial D,\\
   N[u] = 0,  & \text{on } \partial D,
\end{cases} \label{eq:BVP}
\end{equation}
where $\Delta$ denotes the two-dimensional Laplacian and $k>0$ is the flexural wavenumber, which is set by the plate thickness and the frequency of the incident field. The free boundary conditions require that the bending moment $M$ and the Kirchhoff effective shear force $N$ vanish, where
\begin{equation}\label{eq:bendingmom}
M[u] := \nu \Delta u + (1-\nu) \partial_n^2 u , 
\end{equation}
and 
\begin{equation*}
    N[u] :=     \partial_n^3 u +(2-\nu) \partial_n \partial_\tau^2 u +(1-\nu)\kappa (\partial_\tau^2 u- \partial_n^2 u) . 
\end{equation*}
Here $\nu\in(-1,\tfrac12]$ is Poisson's ratio, $\kappa$ is the signed curvature of the boundary, positive for convex obstacles, $n$ is the unit normal vector pointing out of $D$ into the plate, $\tau$ is the counter-clockwise unit tangent, and $\partial_n$ and $\partial_\tau$ denote the corresponding directional derivatives. The Kirchhoff effective shear force combines the transverse shear with the tangential variation of the twisting moment along the boundary and, together with the bending moment, forms the natural boundary conditions for the free plate variational problem. Free plate boundary conditions are frequently used to model holes and perforations in thin plates~\cite{wang2018multiple,movchan2007bloch}.

We study three qualitative methods for this problem. The LSM reconstructs the cavity through approximate solutions of a far-field equation, the FM characterizes it exactly through a range identity for a factorization of the far-field operator, and the DSM evaluates indicator functions directly from the data at little computational cost. We describe the three methods for free plates and compare them numerically under noise, varying Poisson's ratio, multiple obstacles, and different plate boundary conditions.

\subsection{Primary contributions}
In this paper, we show that the theoretical framework for the LSM and DSM can be extended to the free plate. We prove far-field reciprocity and show that the regularized LSM densities blow up outside the cavity, provided $k$ is not an eigenvalue of the free plate transmission problem or exterior free plate problem. A second factorization through the second-kind integral equation of \cite{nekrasov2025boundary} is used to derive estimates on the decay of DSM indicator functionals. Finally, the FM of \cite{zhu2026factorization} is restated in the notation of the paper and, under a well-posedness assumption, extended to $\nu\in(-1,1/2]$, so that the three methods can be compared. 

In contrast with the clamped case, numerical studies of sampling methods for free plate cavities remain limited: the LSM has been tested with near-field data~\cite{bourgeois2020linear}, and direct imaging by reverse time migration~\cite{zhu2025direct} and the factorization method~\cite{zhu2026factorization} have been analyzed for free plates with far-field data. Our primary numerical contribution is a thorough comparison of the LSM, the DSM and the FM for this problem. Using high-order boundary integral solvers, we compare the LSM, both DSM indicators, and the FM on identical far-field data, and find that the resolution of all methods improves with the wavenumber, but none recovers deep, narrow cavities. The LSM and FM are the most robust to noise. Poisson's ratio, which enters the free boundary conditions, affects the LSM and FM images but not the DSM images, including for $\nu=-0.5$ and $\nu=0.5$, which lie outside the range covered by existing well-posedness theory. We also compare three different boundary conditions and find that free cavities give the weakest LSM and FM contrast.

\subsection{Outline of the paper}
The paper is organized as follows. In~\Cref{sec:direct-prob-LDSM}, we describe the forward scattering problem and introduce the associated far-field operator. \Cref{sec:LSM} is devoted to the linear sampling method, where we establish the necessary operator-theoretic results and derive the corresponding reconstruction criteria. \Cref{sec:DSM} develops the direct sampling method and its associated indicator functions. In \Cref{sec:FM} the factorization method is studied. Numerical reconstructions and comparative studies are presented in \Cref{sec:num_results}, where the performance of the three methods is evaluated across a range of test configurations. Finally, \Cref{sec:conclusions} presents our conclusions and discusses directions for future work.

\section{Preliminaries and the direct scattering problem}\label{sec:direct-prob-LDSM}

\subsection{The forward problem and the far-field operator}\label{sec:forward}
We consider the total field $u=u^i+u^s$, where $u^i$ is a known incident field that solves the biharmonic wave equation in $\mathbb{R}^2\setminus\overline{D}$. The scattered field $u^s$ satisfies 
\begin{equation}
\begin{cases}
    \Delta^2 u^s - k^4 u^s = 0, & \text{in } \mathbb{R}^2 \setminus \overline{D}, \\
    M[u^s] = -M[u^i], & \text{on } \partial D, \\
     N[u^s] = -N[u^i], & \text{on } \partial D,
    \label{direct1}
\end{cases}
\end{equation}
together with the Sommerfeld radiation condition
\begin{equation}
{\partial_r u^s} - i ku^s = o ( r^{-1/2} ) , \quad \text{ as } \quad r \rightarrow \infty . \label{direct2}
\end{equation}
The scattered field can be decomposed into a propagating part $u_H$, which solves the Helmholtz equation, and an evanescent part $u_Y$, which solves the modified Helmholtz (Yukawa) equation,
\begin{equation*}
\Delta u_H + k^2 u_H = 0 \, , \qquad \Delta u_Y - k^2 u_Y = 0 \, ,   
\end{equation*} 
in $\mathbb{R}^2 \setminus \overline{D}$. Explicitly, $u_H := -\frac{1}{2k^2}(\Delta-k^2)u^s$ and $u_Y := \frac{1}{2k^2}(\Delta+k^2)u^s$, so that $u^s=u_H+u_Y$; since $u_Y$ decays exponentially, imposing~\eqref{direct2} on $u^s$ constrains only $u_H$, and this suffices for uniqueness~\cite{biwellposed}. Let $\Phi(x,y)$ be the fundamental solution of the biharmonic wave operator, which satisfies 
\begin{equation*}
    \Delta^2\Phi(x,y)-k^4\Phi(x,y)=\delta(x-y) \, ,
\end{equation*}
with the radiation condition~\eqref{direct2}. The fundamental solution is given by the difference of the Helmholtz and Yukawa fundamental solutions:
\begin{equation}
    \Phi(x,y)
      = \frac{i}{8k^2}
        \bigl( H^{(1)}_0(k|x-y|) - H^{(1)}_0(ik|x-y|)\bigr), \label{eq:fundamental_sol}
\end{equation}
with $H^{(1)}_0$ the Hankel function of the first kind and order zero. The Hankel function with imaginary wavenumber decays exponentially, so the asymptotic behavior of $\Phi$ as $|x|\to\infty$ is determined by the first term:
\begin{equation}
    \Phi (x , y )= \frac{e^{i\pi/4} e^{ik|x|}}{\sqrt{8\pi k|x|}}\left\{ \Phi^{\infty}(\hat{x},y)+\mathcal{O}\left(\frac{1}{|x|}\right) \right\} \, , \quad\text{as}\quad|x|\to \infty\,,
    \label{eq:fundamental_sol_ffp}
\end{equation}
where the far-field pattern $\Phi^\infty$ is given by $ \Phi^{\infty}(\hat{x},y) = e^{-ik \hat{x} \cdot  y} / (2k^2)$.
Likewise, the radiating scattered field has a similar expansion
\begin{equation}
u^s(x)= \frac{e^{i\pi/4}e^{ik|x|}}{\sqrt{8\pi k |x|}}\left\{u^{\infty}(\hat{x})+\mathcal{O}\left(\frac{1}{|x|}\right) \right\} \, , \quad\text{as}\quad|x|\to \infty\,, \label{far-fieldpattern}
\end{equation}
where $u^\infty$ is the far-field pattern of $u^s$. 

The far-field operator $\mathcal{F} : L^2(\mathbb{S}^1) \to L^2(\mathbb{S}^1)$ is then given by:
\begin{equation}
    \mathcal{F}[g](\hat{x}) = \int_{\mathbb{S}^1} u^{\infty}(\hat{x}, d) g(d) \, \mathrm{d}s(d).
    \label{far-field}
\end{equation}
All three reconstruction methods make use of this operator. Its kernel records the observation direction in the first argument and the incident direction in the second.

In the remainder of the manuscript, we use the following conventions for notation. We let $s$ denote the arclength and let $L^2$ be the usual space of square integrable functions. We denote the product space by $L^2( \, \cdot \, )^2 := L^2( \, \cdot \,  ) \times L^2( \, \cdot \,  )$.  We also define the trace space $X := H^{-1/2}(\partial D)\times H^{-3/2}(\partial D)$ which contains the free plate boundary traces $(M[u],N[u])|_{\partial D}$. Its dual with respect to the sesquilinear pairing $\langle a,b\rangle_{X\times X^*} := \int_{\partial D} \big(a_1\,\overline{b_1} + a_2\,\overline{b_2}\big)\,ds ,$ extended by continuity from $L^2(\partial D)^2$, is $X^*:=H^{1/2}(\partial D)\times H^{3/2}(\partial D)$, which contains $(\partial_n u,u)|_{\partial D}$. In a standard abuse of notation, we write $u^s(\cdot,d)$ and $u^\infty(\cdot,d)$ to denote the scattered field and the far-field pattern corresponding to incident plane wave data with direction $d$, $u^i(x)=e^{ikx\cdot d}$. We also employ the compact notation $n_x = n(x)$ and $n_y = n(y)$ to distinguish between the normal vector at a point $x$ and the normal vector at $y$. Repeated derivatives are taken successively along the indicated directions, e.g.
\begin{equation*}
    \partial_{n_x}^2 \partial_{\tau_y} \Phi(x,y) = n_x \cdot \nabla_u ( n_x \cdot \nabla_u (\tau_y \cdot \nabla_{v} \Phi(u,v))) |_{u = x, v = y } \, ,
\end{equation*}
where $\nabla_u$ and $\nabla_v$ denote gradients with respect to the first and second arguments.

\subsection{Reciprocity principle}\label{sec:reciprocity}
The far-field operator~\eqref{far-field} has a symmetry due to the forward problem. Interchanging the incident and observation directions and reversing both leaves the far-field pattern unchanged. This reciprocity relation was previously studied in the acoustic scattering case~\cite{coltonkress} and in the biharmonic setting for the clamped~\cite{harris2026sampling} and simply supported~\cite{borges2026supported} boundary conditions. The free-plate boundary condition was treated for the scattered field generated by incident waves from point sources in~\cite{bourgeois2020linear}. Here, we include a short proof that extends the free-plate result to the far-field pattern generated by incident plane waves. This result will be used in \Cref{sec:LSM,sec:FM}.

\begin{theorem}\label{secondreciprocity}
For an incident plane wave $u^{i} = e^{ikx \cdot d}$, $d \in \mathbb{S}^1$, the far-field pattern~\eqref{far-fieldpattern} of the free-plate problem~\eqref{direct1} with Sommerfeld radiation condition~\eqref{direct2} satisfies
\begin{equation*}
    u^{\infty}(\hat{x}, d) = u^{\infty}(-d, -\hat{x}), \qquad \hat x,\, d \in \mathbb{S}^1.
\end{equation*}
\end{theorem}

\begin{proof}
Let $B_R$ be a ball of radius $R$ containing $\overline{D}$. For sufficiently smooth functions $v,w$, Green's second identity for the biharmonic operator~\cite{HsWe2021} is
\begin{equation}
    \int_{{B_R} \setminus D} \big({v} \Delta^2 w  -w\Delta^2{v} \big) \, \text{d} x  
= {\int_{\partial B_R \cup \partial D } \big( w N[v] - v N[ w]  -  \partial_n w M[v] + \partial_n v M[w]   \big) \, \mathrm{d}s \, . }   \label{eq:IBP}
\end{equation}
Let $x\in B_R\setminus\overline{D}$, with $y$ as the integration variable in \eqref{eq:IBP}, and use $v=\Phi(x,y)$ and $w=u^s(y,d)$. Since $\Delta^2 v-k^4v=\delta(x-y)$ and $w$ solves the biharmonic wave equation, the left-hand side becomes $-u^s(x,d)$, while the contribution of $\partial B_R$ in the integrals on the right-hand side vanishes in the limit $R\to\infty$ due to the radiation condition.

Next, using the asymptotic behavior of $\Phi$ as $|x|\to\infty$, we obtain a boundary-integral representation of the far-field pattern:
{\small
\begin{align*}
   u^\infty(\hat{x},d)
&= \frac{1}{2 k^2 }  \int_{\partial D} \bigl( \partial_{n_y} u^s(y,d)\,
   M[u^i(\cdot,-\hat{x})](y)
   - \partial_{n_y} u^i(y,-\hat{x})\, M [u^s(\cdot,d)](y) \bigr)\, \mathrm{d} s_y \\
&\quad - \frac{1}{2 k^2 } \int_{\partial D}  \bigl( u^s(y,d)\,
   N [u^i(\cdot,-\hat{x})](y)
   -  u^i(y,-\hat{x})\, N [u^s(\cdot,d)](y) \bigr)\, \mathrm{d} s_y ,
\end{align*}}
where $u^{i}(y,-\hat{x})$ is the plane wave $e^{-ik\hat{x}\cdot y}$. Exchanging the roles of the two directions gives the analogous representation of $u^\infty(-d,-\hat{x})$. The boundary form in \eqref{eq:IBP} vanishes on $\partial D$ for two plane waves, by Green's identity in $D$, and for two radiating solutions, by Green's identity in $B_R\setminus\overline{D}$ with $R\to\infty$. Hence, subtracting the two formulas and using $u=u^i+u^s$, we obtain
{\small
\begin{align*}
     u^\infty(\hat{x},d) - u^\infty(-d,-\hat{x}) &= \frac{1}{2 k^2 } \int_{\partial D} \big( u (y,-\hat{x}) N [u (\cdot,d)](y) -  u(y,d) N[u(\cdot,-\hat{x})](y) \big) \, \mathrm{d}s_y  \\ &  \quad + \frac{1}{2 k^2 }  \int_{\partial D} \big( - \partial_{n_y} u(y,-\hat{x}) M [u (\cdot,d)](y)  + \partial_{n_y} u (y,d) M [u(\cdot,-\hat{x})](y)  \big) \, \mathrm{d}s_y
\end{align*}
}
Both total fields $u(y,d)$ and $u(y,-\hat{x})$ satisfy the free boundary conditions $M[u]=N[u]=0$ on $\partial D$, so that every term in the integrand vanishes and the result follows. 
\end{proof} 

\section{Linear sampling method}\label{sec:LSM}

The goal of the linear sampling method (LSM) is to find a function $g_z \in L^2(\mathbb{S}^1)$, if such a function exists, for each $z \in \mathbb{R}^2$ such that 
\begin{equation}
    \mathcal{F} [g_z](\hat{x}) = \phi_z(\hat{x}), 
    \label{farfield}
\end{equation}
where $\phi_z(\hat{x}) := \Phi^{\infty}(\hat{x},z) = e^{-ik\hat x\cdot z} / (2k^2)$ is the far-field pattern of the fundamental solution. Then, the reciprocal of the $L^2$-norm of $g_z$ acts as an indicator function for the obstacle:
\begin{equation}
    \mathcal{I}_{\rm LSM}(z) = \| g_z \|^{-1}_{L^2(\mathbb{S}^1)} \, . \label{eq:I-LSM}
\end{equation}
In this section, we show that \eqref{farfield} has no solution if $z\notin\overline D$ and that regularized approximate solutions blow up in the limit of no regularization. 
(In general \eqref{farfield} has no exact solutions for $z\in \overline{D}$ either, though the LSM works with regularized approximate solutions.) As a result, \eqref{eq:I-LSM}  goes to zero whenever the point $z$ is outside of the obstacle. To justify this, we factor $\mathcal F$ into two operators which are easier to analyze and show that $\mathcal{F}$ is compact with dense range (\Cref{sec:farfieldeq}). This allows us to prove that solutions to the far-field equation \eqref{farfield} blow up for points outside the obstacle. This analysis does not allow us to say anything about $\mathcal{I}_{\rm LSM}$ for points inside the obstacle, which is what we use the factorization method for in \Cref{sec:FM}.

\subsection{Factorization of the far-field operator}\label{sec:factorization}
We define the \textit{Herglotz wave function} $v_g$ to be given by:
\begin{equation}
    v_g(x) = \int_{\mathbb{S}^1} e^{ik x\cdot d}\, g(d)\, \text{d}s(d) \, . \label{eq:herglotz_func}
\end{equation}
Then, the \textit{Herglotz wave operator} $ \mathcal{H} : L^2(\mathbb{S}^1) \to X$ is defined by applying the free plate boundary conditions to the Herglotz wave function with input function $g$:
\begin{equation}
    \mathcal{H}[g]=-\left.\binom{M\left[v_g\right]}{N\left[v_g\right]}\right|_{\partial D} .
    \label{Hoperator}
\end{equation}
We also define the \emph{data-to-pattern operator} $ \mathcal{G} : X \to L^2(\mathbb{S}^1)$ to be the operator that maps the free plate boundary data to its far field pattern:
\begin{equation}
    \mathcal{G}\left[ (f_1, f_2)^T \right] = u^\infty,
    \label{Goperator}
\end{equation}
where $u^\infty$ is the far-field pattern of the solution to the following boundary value problem:
\begin{equation}
\begin{cases}
    \Delta^2 u - k^4 u = 0, & \text{in } \mathbb{R}^2 \setminus \overline{D}, \\
    M[u] = f_1 ,  & \text{on } \partial D,  \\
     N[u] = f_2  , & \text{on } \partial D , \\
     \partial_r u - ik u = o(r^{-1/2}) , & \text{as } r \to \infty . 
     \end{cases} \label{eq:bvpf1f2}
\end{equation}
The existence and uniqueness of solutions to this boundary value problem for $(f_1,f_2) \in X$ was recently proved  for any $k$ except at a discrete set \cite{biwellposed}. They also assume that $\nu \in [0,1/2)$, though we expect their arguments to hold for $\nu \in (-1,1/2]$, since the coercivity of the variational form only requires $-1<\nu<1$. This includes auxetic metamaterials ($\nu<0$). Throughout the paper, we assume that the problem \eqref{eq:bvpf1f2} is well-posed for the given values of $k$ and $\nu$. In other words, $k$ is not an eigenvalue of the exterior free plate problem with Poisson ratio $\nu$. In this case, $\mathcal G$ is a bounded operator, and by linearity
\begin{equation}
    \mathcal{F} = \mathcal{G} \mathcal{H} \, .
    \label{Ffactorization}
\end{equation}
Since Herglotz wave functions are smooth, $\mathcal H$ maps $L^2(\mathbb S^1)$ compactly into $L^2(\partial D)^2\subset X$; in \Cref{sec:DSM} we use this restriction. In particular $\mathrm{Range}(\mathcal{F}) \subset \mathrm{Range}(\mathcal{G})$. The next lemma characterizes the range of $\mathcal{G}$ in terms of the far-field pattern of the fundamental solution $\phi_z$.
\begin{lemma}
\label{RangeG}
Let $\mathcal{G}$ be the data-to-pattern operator defined in \eqref{Goperator} and assume that the exterior free plate problem \eqref{eq:bvpf1f2} is well-posed for the given values of $k$ and $\nu$ and that $\mathbb R^2\setminus\overline D$ is connected. Then $\phi_z \in \mathrm{Range}(\mathcal{G})$ if and only if $z \in \overline D$.
\end{lemma}
Before giving the proof we first present a standard result from wave scattering \cite{coltonkress,approach}. 
\begin{lemma}[Rellich]\label{lem:rellich}
    Let $\mathbb R^2\setminus\overline D$ be connected and let $u \in C^2(\mathbb{R}^2 \setminus \overline{D})$ be a solution to the Helmholtz equation $\Delta u + k^2 u = 0$ satisfying
    $$ \lim_{R \to \infty} \int_{\partial B_R} |u|^2 \, \dd s = 0 $$ Then, $u \equiv 0$ in $\mathbb{R}^2 \setminus \overline{D}.$ Furthermore, if $u$ satisfies the radiation condition \eqref{direct2} and $u^\infty \equiv 0$, then $u \equiv 0$.
\end{lemma}
The proof is based on the Fourier-Bessel expansion of $u$ outside a ball. From the expansion, it is clear that the solution decays radially like $R^{-1/2}$ unless the coefficients are identically zero. We may now proceed with a proof of \Cref{RangeG}.

\begin{proof}[Proof of \Cref{RangeG}]
    Let $z \in D$, and let $(f_1,f_2) = ( M[\varphi_z], N[\varphi_z] ) |_{\partial D} $, where $\varphi_z(x) = \Phi(x,z)$ denotes the fundamental solution \eqref{eq:fundamental_sol} centered at $z$. Assuming that the boundary value problem \eqref{eq:bvpf1f2} is well-posed for the given $k$, $\varphi_z$ is the unique solution to \eqref{eq:bvpf1f2}, therefore $\mathcal{G}(f_1,f_2) = \phi_z$ and $\phi_z \in {\mathrm{Range}}(\mathcal{G})$. Moreover, when $z \in \partial D$, 
    $\varphi_z \in H^2_{\rm loc}(\mathbb{R}^2)$~\cite[Lemma~2.2]{bourgeois2020linear}, so its restriction to $\mathbb R^2\setminus\overline D$ is a radiating solution of the biharmonic wave equation in $H^2_{\rm loc}(\mathbb R^2\setminus\overline D)$. We have that $(f_1,f_2) = ( M[\varphi_z], N[\varphi_z] ) |_{\partial D}\in X$, and by uniqueness for \eqref{eq:bvpf1f2}, $\mathcal G$ maps $(f_1,f_2) $ to the far-field pattern of $\varphi_z$, so that $\phi_z \in {\mathrm{Range}}(\mathcal{G})$. 
    
    Now suppose that $z \in \mathbb{R}^2 \setminus \overline{D}$ and $\phi_z \in {\mathrm{Range}(\mathcal{G})}$. Then, there exists a solution $\varphi$ to \eqref{eq:bvpf1f2} whose far-field pattern satisfies $\varphi^\infty= \phi_z$. Since only the Helmholtz parts contribute to the far field,    $\varphi_H^\infty=\Phi_H^\infty(\cdot,z)$, where $\varphi_H$ and $\Phi_H(\cdot,z)$ are the Helmholtz parts of $\varphi$ and $\Phi(\cdot,z)$ as in \Cref{sec:forward}. By \Cref{lem:rellich} and unique continuation, $\varphi_H=\Phi_H(\cdot,z)$ in $\mathbb R^2\setminus(\overline D\cup\{z\})$. Since $\varphi_H$ is a solution to the homogeneous Helmholtz equation, it is smooth away from the boundary. This is a contradiction, since $\Phi_H(\cdot,z)$ is singular at $z$. Therefore $\phi_z \in {\mathrm{Range}}(\mathcal{G})$ only if $z \in\overline{D}$. 
\end{proof} 

A direct consequence of \Cref{RangeG} is that $\phi_z \in \mathrm{Range}(\mathcal{F})$ only if $z \in \overline D$. 

\begin{lemma} \label{lem:Herglotzcompactness}
The Herglotz wave operator $\mathcal{H}$ is compact from $L^2(\mathbb{S}^1)$ to $X$. Also, suppose $k$ is not an eigenvalue of the interior biharmonic problem with free plate boundary conditions, meaning that there does not exist a non-zero solution to the following problem: 
\begin{equation}
\begin{cases}
    \Delta^2 u - k^4 u = 0, & \text{in } D, \\
    M[u] = 0 ,  & \text{on } \partial D,  \\
     N[u] = 0  , & \text{on } \partial D . \\
     \end{cases} 
\end{equation}
Then, $\mathcal{H}_{}$ is also injective. 
\end{lemma}
\begin{proof}
To show compactness, we observe that the Herglotz wave functions $v_g$ are smooth solutions to the Helmholtz equation, therefore $v_g \in H^\infty_{\rm loc}(\mathbb{R}^2 )$ and $\mathcal{H}[g] \in H^\infty(\partial D)$ by standard Sobolev trace estimates. Therefore, $\mathcal{H}$ is compact due to the standard Sobolev embedding. If $\mathcal{H}[g] = 0$, then $v_g|_D$ solves the interior biharmonic eigenvalue problem with homogeneous free plate data. By assumption, $k$ is not an eigenvalue of the interior free plate problem, so $v_g \equiv 0$ in $D$, and hence in $\mathbb{R}^2$ by analyticity, so $g = 0$.
\end{proof}

\subsection{Far-field equation and regularization} \label{sec:farfieldeq}

We are interested in understanding the properties of the far-field equation and its solutions. The following theorem says that, under appropriate conditions, the far-field operator $\calF$ is compact and injective with dense range:

\begin{theorem}
\label{Foperatorproperties}
Suppose that the exterior free plate problem \eqref{eq:bvpf1f2} is well-posed for the given values of $k$ and $\nu$, and also that $k$ is not a free plate transmission eigenvalue, meaning that there is no nontrivial pair $(p, q) \in H^2_{\rm loc}(\mathbb{R}^2 \setminus \overline{D}) \times H^2(D)$ satisfying
\begin{equation}
\begin{cases}
    \Delta p - k^2 p = 0 \ \ \mathrm{in} \ \mathbb{R}^2 \setminus \overline{D} \, , \qquad \\
    \Delta q + k^2 q = 0 \ \ \mathrm{in} \ D \, , \\
    M[p + q] = N[p + q] = 0 \ \ \mathrm{on} \ \partial D \, ,
\end{cases}
\label{eigenvalueproblem}
\end{equation}
where $p$ decays exponentially as $|x|\to\infty$. Then $\mathcal{F}$ is compact, injective, and has dense range from $L^2(\mathbb{S}^1) \to L^2(\mathbb{S}^1)$.
\end{theorem}
\begin{proof}
The proof follows as in \cite{borges2026supported,harris2026sampling}, we reproduce it for completeness. The compactness of the far-field operator follows from~\Cref{lem:Herglotzcompactness} since $\mathcal{H}$ is compact and $\mathcal{G}$ is bounded. If $\mathcal{F}[g] = 0$, the scattered field $u^s$ for the incident field $v_g$ has zero far field, so by Rellich's lemma, $u^s_{H}=0$ and $u^s=u^s_{Y}$. Since $(\Delta+k^2)v_g=0$ and $M[v_g+u^s]=N[v_g+u^s]=0$ on $\partial D$, the pair $(u^s, v_g|_D)$ solves~\eqref{eigenvalueproblem}. Since $k$ is not a free plate transmission eigenvalue, $v_g \equiv 0$ in $D$, and hence is zero in $\mathbb{R}^2$, therefore $g \equiv 0$. Thus $\mathcal{F}$ is injective.

For the dense range, \Cref{secondreciprocity} can be used to write the adjoint as $\mathcal{F}^*[g](\hat{x}) = \int_{\mathbb{S}^1} \overline{u^\infty(-\hat{x},-d)}\, g(d)\, \dd s(d)$. One can apply the same reasoning as before to say that $\mathcal{F}^*$ is injective. Therefore, $\overline{\mathrm{Range}(\mathcal{F})} = (\ker\mathcal F^*)^\perp = L^2(\mathbb{S}^1)$.
\end{proof}
Whether the free plate transmission eigenvalues form a discrete set is, to our knowledge, an open question. Since $\mathcal F$ is compact, \eqref{farfield} is ill-posed, and we use Tikhonov regularization to find the minimizer of the following functional:
\begin{equation}\label{eq:farfieldeq_regularized}
    \| \mathcal{F} [g_z] - \phi_z \|_{L^2(\mathbb{S}^1)}^2 +\alpha \|g_z \|_{L^2(\mathbb{S}^1)}^2, 
\end{equation}
where $\alpha > 0$ is a regularization parameter and $\alpha \|g_z \|_{L^2(\mathbb{S}^1)}^2$ has been added to improve the conditioning of the original equation. For each $z$ and each $\alpha$, we denote the minimizer of \eqref{eq:farfieldeq_regularized} by $g_z^{\alpha}$.

\begin{theorem}
\label{indicator}
Under the assumptions of \Cref{Foperatorproperties}, let $z \in \mathbb{R}^2 \setminus \overline{D}$ and let $\{ g_z^{\alpha} \} \subset L^2(\mathbb{S}^1)$ satisfy
\begin{equation} \label{eq:Flimit}
    \lim_{\alpha \to 0}
    \| \mathcal{F} [g_z^{\alpha}] - \phi_z \|_{L^2(\mathbb{S}^1)} = 0.
\end{equation}
Then $\lim_{\alpha \to 0} \| g_z^{\alpha} \|_{L^2(\mathbb{S}^1)} = \infty$.
\end{theorem}

\begin{proof}
Since $\mathcal{F}$ has dense range, we know that for $\phi_z \in L^2(\mathbb{S}^1)$ such a family $\{g_z^\alpha\}$ satisfying \eqref{eq:Flimit} exists and is given by the family of functions that minimizes \eqref{eq:farfieldeq_regularized}. If $\| g_z^{\alpha_i} \|\le C$ along a sequence $\alpha_i\to0$, a subsequence converges weakly to some $g_z$, and compactness of $\mathcal F$ gives $\mathcal{F}[g_z] = \phi_z$. But then $\phi_z\in\mathrm{Range}(\mathcal G)$ by~\eqref{Ffactorization}, contradicting \Cref{RangeG}, therefore $\lim_{\alpha \to 0} \| g_z^{\alpha} \|_{L^2(\mathbb{S}^1)} = \infty$.
\end{proof}

\Cref{indicator} implies that the LSM indicator $\mathcal{I}_{\rm LSM}(z) = \| g_z \|^{-1}_{L^2(\mathbb{S}^1)} $ tends to zero as $\alpha\to 0$ for every $z\notin\overline D$. The theorem says nothing about $z\in D$, which motivates the factorization method for the free plate scattering problem in \Cref{sec:FM}. The theorem concerns exact data and the limit $\alpha\to0$. In \Cref{sec:num_results} the data are noisy and $\alpha$ is chosen by the discrepancy principle, so the theorem motivates, but does not justify, the indicator used there. 

\section{Direct sampling method}\label{sec:DSM}

The Direct Sampling Method (DSM) avoids solving $\mathcal{F}[g] = \phi_z$ entirely by applying $\mathcal F$ directly to the far-field pattern of a point source, through the indicators
\begin{align}
    \Ione (z) \coloneqq \big| \langle \phi_z, \mathcal{F} [\phi_z ] \rangle_{L^2(\mathbb{S}^1)} \big|^{\rho/2}, \quad \text{ and } \quad
    \Itwo (z) \coloneqq \| \mathcal{F}[\phi_z] \|^\rho_{L^2(\mathbb{S}^1)},       \label{eq:imaging-functions-DSM} 
   \end{align} 
where $\rho > 0$ is a positive exponent used to refine the displayed contrast of the imaging functionals. The DSM is a popular method for inverse acoustic scattering~\cite{li2012direct} and was analyzed for clamped~\cite{HLL-biharmonic} and supported~\cite{borges2026supported} plates. We follow~\cite{HLL-biharmonic,borges2026supported} using a factorization of $\mathcal F$ through the boundary integral formulation of the free plate recently developed in \cite{nekrasov2025boundary}.

\subsection{Integral formulation for the free plate}\label{sec:free_IE}

 Adopting the formulation for the free plate problem appearing in \cite{nekrasov2025boundary, agocs2026integral}, we write the scattered field $u^s$ in terms of unknown boundary densities $\rho_1$ and $\rho_2$: 
\begin{align}
u^s(x)
=
\int_{\partial D}
\left(
\partial_{ n_y}\Phi(x,y)\,\rho_1(y)
+
\frac{1+\nu}{2}\,\partial_{\tau_y}\Phi(x,y)\,\mathcal{H}_{\rm Lap}[\rho_1](y)
+
\Phi(x,y)\,\rho_2(y)
\right)\,\dd s_y, \label{scatteredus}
\end{align}
where the Hilbert transform $\mathcal{H}_{\rm Lap}$ of a function $f$ on $\partial D$ is given by the principal value integral
\begin{align*}
\mathcal{H}_{\rm Lap}[f]({x})=\mathrm{p.v.}\int_{\partial D} \frac{({x}-{y}) \cdot {\tau}({y})}{\pi|{x}-{y}|^2} f({y}) \mathrm{d} s_{y}
\end{align*}
and the Laplace double layer potential $\mathcal{D}_{\rm Lap}$ of a function $f$ on $\partial D$ is given by
\begin{align*}
\mathcal{D}_{\rm Lap}[f]({x})=\int_{\partial D} \frac{({x}-{y}) \cdot {n}({y})}{2 \pi|{x}-{y}|^2} f({y}) \mathrm{d} s_y.
\end{align*}
Imposing the boundary conditions on $u = u^s + u^i$ gives the system~\cite{nekrasov2025boundary,agocs2026integral}
\begin{equation}
\left(\begin{array}{cc}
- \frac{1-\beta^2}{2} I & 0 \\
0 & \frac{1}{2} I
\end{array}\right)\binom{\rho_1}{\rho_2}+\left(\begin{array}{cc}
\mathcal{K}_{11} & \mathcal{K}_{12} \\
\mathcal{K}_{21} & \mathcal{K}_{22}
\end{array}\right)\binom{\rho_1}{\rho_2}
= - \binom{M[u^i] }{ N[u^i] }
\label{eq:free_IE}
\end{equation}
where $\beta=\frac{1+\nu}{2}$ and $\mathcal{K}_{11}$ and $\mathcal{K}_{21}$ are given by: 
\begin{align*}
    \mathcal{K}_{11}  &= \mathcal{K}_{11}^a+\beta\left(\mathcal{K}_{11}^b+\frac{\beta}{2} \mathcal{H}_{\rm Lap}\right) \mathcal{H}_{\rm Lap}-2 \beta^2\mathcal{D}^2_{\rm Lap} \, , \\
    \mathcal{K}_{21} &= \left(-\frac{\beta}{2} \frac{\mathrm{~d}}{\mathrm{~d} s} \mathcal{H}_{\rm Lap}+\mathcal{K}_{21}^a\right)+\mathcal{K}_{21}^b \mathcal{H}_{\rm Lap} \, ,
\end{align*}
where the kernels of $\mathcal{K}_{11}^a,\mathcal{K}_{11}^b, \mathcal{K}_{12}, \mathcal{K}_{21}^a, \mathcal{K}_{21}^b, $ and $\mathcal{K}_{22}$ are given by:
\begin{align*}
& K_{11}^a=\Phi_{{ n}_{{x}} { n}_{{x}} { n}_{{y}}}+\nu \Phi_{{\tau}_{{x}} {\tau}_{{x}} { n}_{{y}}} \\
& K_{11}^b=\Phi_{{ n}_{{x}} { n}_{{x}} {\tau}_{{y}}}+\nu \Phi_{{\tau}_{{x}} {\tau}_{{x}} {\tau}_{{y}}} \\
& K_{12}=\Phi_{{ n}_{{x}} { n}_{{x}}}+\nu \Phi_{{\tau}_{{x}} {\tau}_{{x}}}, \\
& K_{21}^a=\Phi_{{ n}_{{x}} { n}_{{x}} { n}_{{x}} { n}_{{y}}}+(2-\nu) \Phi_{{ n}_{{x}} {\tau}_{{x}} {\tau}_{{x}} { n}_{{y}}}+(1-\nu) \kappa({x})\left(\Phi_{{\tau}_{{x}} {\tau}_{{x}} { n}_{{y}}}-\Phi_{{ n}_{{x}} { n}_{{x}} { n}_{{y}}}\right), \\
& K_{21}^b=\Phi_{{ n}_{{x}} { n}_{{x}} { n}_{{x}} {\tau}_{{y}}}+(2-\nu) \Phi_{{ n}_{{x}} {\tau}_{{x}} {\tau}_{{x}} {\tau}_{{y}}}+(1-\nu) \kappa({x})\left(\Phi_{{\tau}_{{x}} {\tau}_{{x}} {\tau}_{{y}}}-\Phi_{{ n}_{{x}} { n}_{{x}} {\tau}_{{y}}}\right), \\
& K_{22}=\Phi_{{ n}_{{x}} { n}_{{x}} { n}_{{x}}}+(2-\nu) \Phi_{{ n}_{{x}} {\tau}_{{x}} {\tau}_{{x}}}+(1-\nu) \kappa({x})\left(\Phi_{{\tau}_{{x}} {\tau}_{{x}}}-\Phi_{{ n}_{{x}} { n}_{{x}}}\right) .
\end{align*}
where subscripts with respect to $n$ and $\tau$ denote partial derivatives with respect to the normal and tangent vectors, respectively. The representation \eqref{scatteredus} was carefully chosen so that the integral operators in \eqref{eq:free_IE} are compact. The main result for this integral representation is that it is a Fredholm equation of the second kind \cite[Theorem~3]{nekrasov2025boundary}:
\begin{theorem}\label{thm:fredholm}
Let $\partial D$ be smooth and $-1<\nu\le1/2$. Then \eqref{eq:free_IE} is a Fredholm equation of the second kind on $L^2(\partial D)\times L^2(\partial D)$.
\end{theorem}

Let $\mathcal{Q}$ denote the operator on the left-hand side of \eqref{eq:free_IE}: 
\begin{equation*}
   \mathcal{Q} := \left(\begin{array}{cc}
- \frac{1-\beta^2}{2} I +\mathcal{K}_{11} & \mathcal{K}_{12} \\
\mathcal{K}_{21} & \frac{1}{2} I + \mathcal{K}_{22}
\end{array}\right)
\end{equation*}
In practice, we observe that the operator is invertible except at a discrete set of wavenumbers. Whenever we use the factorization~\eqref{eq:factorization2} below, we assume that $k$ is such that $\mathcal{Q}$ is invertible. The bounded inverse theorem then gives a bounded $\mathcal{Q}^{-1}$ on $L^2(\partial D)^2$ with
\begin{equation*}
    \begin{pmatrix}
        \rho_1 \\
        \rho_2
    \end{pmatrix}
    = - \mathcal{Q}^{-1}
    \begin{pmatrix}
        M[u^i] \\
         N[u^i]   
    \end{pmatrix}.
\end{equation*}
Then, from \eqref{eq:fundamental_sol_ffp} and \eqref{scatteredus}, the far-field pattern of the scattered field is given by:
{\small\begin{equation}
u^\infty(\hat x,d)=\frac{1}{2k^2}\int_{\partial D}\Big(\partial_{n_y}e^{-ik\hat x\cdot y}\,\rho_1(y)
+\frac{1+\nu}{2}\,\partial_{\tau_y}e^{-ik\hat x\cdot y}\,\mathcal{H}_{\rm Lap}[\rho_1](y)
+e^{-ik\hat x\cdot y}\,\rho_2(y)\Big)\,ds(y).
\label{eq:ff-from-densities}
\end{equation}}\noindent
Therefore, we define the following operator $\mathcal{M}^{\infty} : L^2(\partial D)^2 \to L^2(\mathbb{S}^1)$ which maps from boundary densities to the far-field pattern:
{\small
\begin{equation*}
\mathcal M^\infty[(\rho_1,\rho_2)^T](\hat x):=\frac{1}{2k^2}\int_{\partial D}\Big(\partial_{n_y}e^{-ik\hat x\cdot y}\,\rho_1(y)
+\frac{1+\nu}{2}\,\partial_{\tau_y}e^{-ik\hat x\cdot y}\,\mathcal{H}_{\rm Lap}[\rho_1](y)
+e^{-ik\hat x\cdot y}\,\rho_2(y)\Big)\,ds(y).
\end{equation*}}\noindent
Consequently, for an incident plane wave $u^i$,
\begin{equation}
    u^{\infty}(\cdot, d) = -\mathcal{M}^{\infty} \mathcal{Q}^{-1}
    \begin{pmatrix}
        M[u^i] \\[2pt]
 N[u^i]    \end{pmatrix} ,
    \label{farfield-expression}
\end{equation}
allowing us to write the far-field operator as
\begin{equation}\mathcal{F} = \mathcal{M}^{\infty} \mathcal{Q}^{-1} \mathcal{H}_{}  \label{eq:factorization2}\end{equation}
provided that $\mathcal{Q}^{-1}$ exists.

\subsection{Properties of the imaging functions}

We use this factorization to describe the decay of the indicators away from $D$. The exponent $\rho$ changes the decay rate of the displayed indicator without changing where the underlying functional vanishes. We write $\dis(z,D) := \inf_{y\in D}|z-y|$.

\begin{theorem}\label{besselupperbound}
Assume that $\mathcal Q$ is invertible and let $\Ione (z) \coloneqq \big| \langle \phi_z, \mathcal{F} [\phi_z ] \rangle_{L^2(\mathbb{S}^1)} \big|^{\rho/2}$. Then
\begin{equation*}
\Ione(z) = \mathcal{O} \big( \dis (z,D)^{-\rho/2} \big) \, , \quad\text{as } \dis(z, D) \to \infty.
\end{equation*}
\end{theorem}
\begin{proof}
The factorization \eqref{eq:factorization2} allows us to write the first DSM indicator in terms of two boundary factors whose dependence on $z$ is given by Bessel functions. By Cauchy--Schwarz,
\begin{align}
    \big| \langle \phi_z, \mathcal{F} [\phi_z] \rangle_{L^2(\mathbb{S}^1)} \big|^{\rho/2}
    &= \big| \langle (\mathcal{M}^{\infty})^{*} [\phi_z], \mathcal{Q}^{-1} \mathcal{H}_{} [\phi_z] \rangle \big|^{\rho/2} \nonumber \\
    &\leq C \| (\mathcal{M}^{\infty})^{*} [\phi_z] \|_{L^2(\partial D)^2}^{\rho/2}\, \| \mathcal{H}_{} [\phi_z] \|_{L^2(\partial D)^2}^{\rho/2} \, , \label{eq:innerprod}
\end{align}
since $\mathcal{Q}$ has bounded inverse, where $(\mathcal{M}^{\infty})^{*}$ is the adjoint of $\mathcal{M}^\infty$ given by
\begin{align*}
( \mathcal{M}^{\infty} )^* [\phi_z] (x) &= \frac{1}{2k^2}\begin{bmatrix} \partial_{ n_x}v_{\phi_z}  -
\frac{1+\nu}{2}\mathcal{S}_{\tau}[\partial_{\tau_x}v_{\phi_z}]\\ 
v_{\phi_z} \end{bmatrix} \bigg|_{\partial D} \, ,
\end{align*}
for $x \in \partial D$, where $v_{\phi_z}$ is the Herglotz wave function~\eqref{eq:herglotz_func} with density $\phi_z$ and $\mathcal{S}_\tau$ is $-2$ times the tangential derivative of the Laplace single layer operator 
\begin{align*}
\mathcal{S}_\tau[f]({x})=\mathrm{p.v.}\int_{\partial D} \frac{({x}-{y}) \cdot {\tau}({x})}{\pi|{x}-{y}|^2} f({y}) \mathrm{d} s({y}) \, ,
\end{align*}
which is also minus the adjoint of $\mathcal{H}_{\rm Lap}$ with respect to the $L^2(\partial D)$ inner product. Also note that
$$v_{\phi_z}(x)=\frac{1}{2k^2}\int_{\mathbb{S}^1}   e^{ik(x-z) \cdot d} \, \dd s(d) = \frac{\pi}{k^2} J_0(k|x-z|),$$
where $J_0$ is the Bessel function of the first kind of order zero. Since $\mathcal{H}_{\mathrm{Lap}}$ is bounded on $L^2(\partial D)$~\cite{nekrasov2025boundary}, so is $\mathcal{S}_\tau$, and the trace theorem gives
\begin{equation*}
    \| (\mathcal{M}^{\infty})^{*} [\phi_z] \|_{L^2(\partial D)^2} \leq C \| J_0(k| \,  \cdot \, -z|) \|_{H^4( D )}.
\end{equation*}
The other term in inequality \eqref{eq:innerprod} can be written in terms of $J_0$ as well, i.e. 
\begin{equation*}
    \mathcal{H}_{}[\phi_z] = -\frac{\pi}{k^2} \big( M[J_0(k|\cdot - z|)], \,   N[J_0(k|\,\cdot \,-z|)] \, \big)^T ,
\end{equation*}    
and since $N$ involves third derivatives, the trace theorem gives
\begin{equation*}
     \| \mathcal{H}_{} [\phi_z] \|_{L^2(\partial D)^2} \leq C \| J_0(k |\cdot - z | ) \|_{H^4(D)} .
\end{equation*}
Finally, by standard estimates~\cite[Lemma~3.2]{HLL-biharmonic},
\begin{equation*}
\| J_0(k|\cdot-z|) \|^2_{H^4(D)} = \mathcal{O}\big(\dis (z,D)^{-1} \big) \quad\text{as } \dis (z,D) \to \infty,
\end{equation*}
so both norms in~\eqref{eq:innerprod} are $\mathcal O(\dis(z,D)^{-1/2})$, and the claim follows.
\end{proof} 

The second DSM indicator exhibits the same rate of decay without assuming that $\mathcal{Q}$ is invertible.

\begin{theorem}\label{resolution2}
Assume that the exterior free plate problem~\eqref{eq:bvpf1f2} is well-posed. Let $\Itwo (z) \coloneqq \| \mathcal{F}[\phi_z] \|^\rho_{L^2(\mathbb{S}^1)}$. Then
\begin{equation*}
\Itwo(z) = \mathcal{O} \big( \dis (z,D)^{-\rho/2} \big) \quad\text{as } \dis(z, D) \to \infty.
\end{equation*}
\end{theorem}
\begin{proof}
Since $\mathcal G$ is bounded from $L^2(\partial D)^2$ to $L^2(\mathbb{S}^1)$,
\begin{equation*}
\|\mathcal F[\phi_z]\|_{L^2(\mathbb S^1)}\le C\|\mathcal{H}_{} [\phi_z] \|_{L^2(\partial D)^2}\le C\|J_0(k|\cdot-z|)\|_{H^4(D)} = \mathcal O(\dis(z,D)^{-1/2}),
\end{equation*}
as in the proof of \Cref{besselupperbound}.
\end{proof}

Following the proof of~\cite[Theorem~4.5]{borges2026supported}, we can show that the two imaging functionals control each other, under the assumption that the exterior free plate problem is well-posed. Specifically, there exist constants $ c_1, c_2 > 0 $ such that
\begin{equation*}
c_1 | \Itwo (z) |
\le 
 | \Ione(z)  | \le  
c_2  | \Itwo(z) |^{1/2}
\end{equation*}
for all $z \in \mathbb{R}^2 $, where $\Ione$ and $\Itwo$ are defined with the same $\rho$. The upper bound follows from the Cauchy--Schwarz inequality, $|\langle\phi_z,\mathcal F[\phi_z]\rangle|\le\|\phi_z\|\,\|\mathcal F[\phi_z]\|$, since $\|\phi_z\|_{L^2(\mathbb S^1)}=\sqrt{2\pi}/(2k^2)$ is independent of $z$. For the lower bound, the identity of~\cite[Lemma~4.4]{borges2026supported} is replaced by $\mathcal F-\mathcal F^*=\frac{i}{4\pi}\mathcal F^*\mathcal F$, which follows from the unitarity of $I+\frac{i}{4\pi}\mathcal F$~\cite[Theorem~3.3(c)]{zhu2026factorization} and yields
$|\langle\phi_z,\mathcal F[\phi_z]\rangle|\ge|\langle\phi_z,\Im(\mathcal F)[\phi_z]\rangle|
=\frac{1}{8\pi}\|\mathcal F[\phi_z]\|^2$. Raising both bounds to the power $\rho/2$ gives the result. Consequently, both imaging functionals are expected to provide comparable reconstructions of $D$, and indeed, this is what is observed numerically.

A related far-field imaging function based on reverse time migration,
which is proportional to $\mathcal I_{\mathrm{DSM-2}}$ with $\rho=2$, was analyzed for the standard plate boundary conditions, including the free plate, in~\cite{zhu2025direct}; numerical results were reported there only for clamped obstacles.

\section{Factorization method}\label{sec:FM}

The LSM indicator is guaranteed to be small for $z$ outside of $D$, however \Cref{indicator} says nothing about the indicator for $z$ inside of $D$. Instead, the factorization method gives an indicator  that takes on positive values if and only if $z \in \overline{D}$. This is done by constructing an operator out of $\mathcal{F}$ whose range is identical to that of $\mathcal{G}$. This indicator was first developed and analyzed for the free plate by \cite{zhu2026factorization}, and we restate their main results here for completeness. The function spaces and notation have also been modified for presentation.

In order to define the indicator for the factorization method, we define
\begin{equation}\label{Fsharp}
    \mathcal{F}_{\#} := | \Re({\mathcal{F}}) | + | \Im({\calF}) | \, , 
\end{equation}
where $\Re(A) := \frac12(A + A^*) $ and $\Im(A) := \frac{1}{2i} (A - A^*)$. Both $ \Re({\mathcal{F}}) $ and $ \Im({\calF})$ are self-adjoint operators, and their absolute values are defined by taking the absolute value of their eigenvalues. The advantage of this formulation is that the operator $\calF_{\#}$ is also self-adjoint, even when $\calF$ is not self-adjoint, for example in the case of noisy measurements. We denote by $\mu_j$ and $\psi_j$ the eigenvalues and eigenvectors of $\calF_{\#}$: 
\begin{equation*}
    \calF_{\#} \psi_j = \mu_j \psi_j \, , \qquad {\rm for } \ \, j = 1, 2, ... \, .
\end{equation*}
Recall that $\mathcal{F}$ is a compact operator, therefore the eigenvalues $\mu_1 \geq \mu_2 \geq ... \geq 0$ tend to zero and $\psi_j$ form an orthonormal basis of $L^2(\mathbb{S}^1)$. Since the nullspace of ${\calF}_{\#}$ is equal to the nullspace of $\calF$, the eigenvalues of ${\calF}_{\#}$ are strictly positive when $\mathcal{F}$ is injective, i.e. the conditions of \Cref{Foperatorproperties}. 
Then, for $z \in \mathbb{R}^2$, we can define the FM indicator to be:
\begin{equation}\label{FMindicator}
    \mathcal{I}_{\rm FM}(z) := \left[ \sum_j \frac{|\langle \phi_z, \psi_j \rangle|^2}{\mu_j} \right]^{-1} \, ,
\end{equation}
where $\langle \cdot , \cdot \rangle$ denotes the inner product on $L^2(\mathbb{S}^1)$ and we use the convention that the reciprocal of a divergent series is zero. The main theoretical result in this section is to show that the indicator $\mathcal{I}_{\rm FM}$ is positive whenever $z \in \overline{D}$ and zero otherwise. 

Next, we define the thin plate double layer operator $\mathcal{D}$ as the following integral operator on $\partial D$:
\begin{equation*}
    \mathcal{D}[
        \rho ] (x) = \int_{\partial D} 
         M_y \Phi(x,y) \rho_1(y) + N_y \Phi(x,y) \rho_2(y)  
    \, \dd s_y \, ,
\end{equation*}
where $M_y$ and $N_y$ denote the operators $M$ and $N$ applied with respect to $y$ and where the integral above is interpreted in a principal value sense whenever $x \in \partial D$. We also define the hypersingular operator $\mathcal{D}'$ as the free plate boundary conditions applied to the double layer operator:
\begin{equation*}
    \mathcal{D}'[
        \rho ](x) = \int_{\partial D} \begin{pmatrix}
         M_x M_y \Phi(x,y) \rho_1(y) + M_x N_y \Phi(x,y) \rho_2(y)    \\
         N_x M_y \Phi(x,y) \rho_1(y) + N_x N_y \Phi(x,y) \rho_2(y)
    \end{pmatrix}
    \, \dd s_y \, ,
\end{equation*}
where $M_x$ and $N_x$ denote the operators $M$ and $N$ applied with respect to $x$. Then, we can factor the far-field operator  with the help of this operator:
\begin{theorem}[~\cite{zhu2026factorization}, Theorem 3.13]\label{thm:GDG}
Suppose that the exterior free plate problem \eqref{eq:bvpf1f2} is well-posed and let $\mathcal{D}'$ be defined as above. Then, we can write $\mathcal{F}$ as:
\begin{equation*}
    {\calF} = - 2k^2 {\mathcal{G}} \mathcal{D'}^*\mathcal{G}^* \, .
\end{equation*}
\end{theorem}
\begin{proof}
    First, we compute $\calH^* : X^\ast \to L^2(\mathbb{S}^1)$. Taking $g \in L^2(\mathbb{S}^1)$ and $\rho \in X^\ast$, we have:
    \begin{align*}
        \langle \calH_{}[g],\rho \rangle_{X\times X^*} &= - \int_{\partial D} M[v_g] \bar{\rho}_1  + N[v_g] \bar{\rho}_2  \, \dd s(x) \\
        &= -  \int_{\mathbb{S}^1} g(d) {\left( \int_{\partial D} M[e^{ik x\cdot d}] \,  \bar{\rho}_1  +  N[e^{ik x\cdot d}]\, \bar{\rho}_2 \  \dd s(x) \right) } \dd s(d)  \, ,
    \end{align*}
From which it is clear that $\calH^*_{}$ is given by:
\begin{equation*}
    \calH^*_{}[\rho](d) = -\int_{\partial D} M[e^{-ik x\cdot d}] \,  {\rho}_1  +  N[e^{-ik x\cdot d}]\, {\rho}_2 \  \dd s \, ,
\end{equation*}
Now also notice that for $\rho \in X^*$, $\mathcal{D}[\rho]$ is a solution to the free plate boundary value problem \eqref{eq:bvpf1f2} with $(f_1,f_2) = \mathcal{D}'[\rho] \in X$. Applying the data-to-pattern operator to $\mathcal{D}'[\rho]$ recovers the far-field pattern of $\mathcal{D}[\rho]$:
\begin{equation*}
    \calG \mathcal{D}'_{}[\rho](d) = \frac{1}{2k^2} \int_{\partial D} M[e^{-ik x\cdot d}] \,  {\rho}_1  +  N[e^{-ik x\cdot d}]\, {\rho}_2 \  \dd s  \, ,
\end{equation*}
Therefore, after taking adjoints, $\mathcal{H} = -2k^2 \calD'^* \calG^*$. Using the identity \eqref{Ffactorization} returns the desired result.
\end{proof}

Recall that $z \in \overline{D} $ if and only if $\phi_z $ is in the range of $\calG$, therefore our aim is to construct an operator with the same range as $\calG$. The following theorem says that $\calF_{\#}^{1/2}$ suffices:

\begin{theorem}[~\cite{zhu2026factorization}, Theorem 3.15]\label{thm:rangeFsharp}
    Suppose that $k$ is not an eigenvalue of the free plate transmission problem and that the exterior free plate problem \eqref{eq:bvpf1f2} is well-posed. Then,
    $$ {\rm Range}(\calF_{\#}^{1/2}) = {\rm Range}(\calG) \, , $$
    where the square root of a self-adjoint operator is defined by taking the square root of its eigenvalues.
\end{theorem}

The proof is found in \cite{kirschgrinberg2008,zhu2026factorization}  and we omit it here for brevity. The proof shows that $ \calF_{\#} = \calG \mathcal{T}_{\#} \calG^*$ for some coercive $\mathcal{T}_{\#}$, so that $\mathcal{T}_{\#}$ doesn't disturb the spectrum of $\mathcal{G} \mathcal{G}^*$ enough to change the range. Finally, we have the characterization of $D$ using the range of $\calF_{\#}^{1/2}$:

\begin{theorem}[~\cite{zhu2026factorization}, Theorem 3.17] Suppose that $k$ is not a free plate transmission eigenvalue and that the exterior free plate problem \eqref{eq:bvpf1f2} is well-posed. Then, for $z \in \mathbb{R}^2$,
$$ z \in \overline{D} \iff \phi_z \in {\rm Range}(\calF_{\#}^{1/2}) \iff \calI_{\rm FM}(z) > 0 \, ,$$
\end{theorem}
\begin{proof}
    The first equivalence follows from \Cref{RangeG} and \Cref{thm:rangeFsharp}. For the second equivalence, let  $\mu_j$ denote the eigenvalues and $\psi_j$ denote the eigenvectors of $\calF_{\#}$. If $\phi_z \in {\rm Range}(\calF_{\#}^{1/2})$, then there exists $\psi \in L^2(\mathbb{S}^1)$ such that $\calF_{\#}^{1/2} \psi = \phi_z$. Then, $$\langle \phi_z , \psi_j \rangle = \langle \calF_{\#}^{1/2} \psi , \psi_j \rangle = \langle \psi , \calF_{\#}^{1/2}  \psi_j \rangle = \mu^{1/2}_j \langle \psi , \psi_j \rangle \, , $$
    Therefore, $$ \calI_{\rm FM}(z) = \sum_j \frac{|\langle \phi_z, \psi_j \rangle|^2}{\mu_j} = \sum_j |\langle \psi, \psi_j \rangle|^2 = \| \psi \|^2 < \infty \, , $$
    On the other hand, suppose that $\mathcal{I}_{\rm FM}(z) > 0$ and let $\psi := \sum_j \mu_j^{-1/2} \langle \phi_z, \psi_j \rangle \psi_j$. This series converges in $L^2(\mathbb{S}^1)$, since $\| \psi \|^2_{L^2(\mathbb{S}^1)} = \sum_j \frac{|\langle \phi_z, \psi_j \rangle|^2}{\mu_j} $, which converges. Also, $\mathcal{F}_{\#}^{1/2} \psi = \sum_j \langle \phi_z, \psi_j \rangle \psi_j = \phi_z$. Therefore,  $\phi_z \in {\rm Range}(\calF^{1/2}_{\#})$ if and only if $\mathcal{I}_{\rm FM} > 0$.
\end{proof}
Hence $D$ is uniquely determined by the indicator function for the FM. It is possible to show the same properties hold for the operator $(\mathcal{F}^* \mathcal{F})^{1/4}$ \cite{kirschgrinberg2008,zhu2026factorization} using the fact that $\mathcal{F}$ is normal. We omit these results here and instead use $\mathcal{F}_{\#}^{1/2}$ everywhere since these results also hold for noisy measurements. The implementation of $\mathcal{I}_{\rm FM}$, including the truncation and regularization of the sum \eqref{FMindicator} is described in \Cref{sec:num_results}. 

\begin{remark}
In~\cite{zhu2026factorization}, $\nu\in[0,\frac12)$ is part of the model, due to the well-posedness results in~\cite{biwellposed}. In the proofs
of~\cite[Theorems~3.13--3.17]{zhu2026factorization}, $\nu$ is only used through the well-posedness of~\eqref{eq:bvpf1f2}, which we assume, and through the coercivity of $a(v,\overline v)+|v|^2$ on $H^2$, where 
$a(v,w)=\int\nu\,\Delta v\,\overline{\Delta w}+(1-\nu)\sum_{i,j}\partial_{ij}v\, \overline{\partial_{ij}w}\,dx$ in~\cite[Theorem~3.14(a),(c)]{zhu2026factorization}. Since $|\Delta v|^2\le 2\sum_{i,j}|\partial_{ij}v|^2$, we have $a(v,\overline v)\ge\min\{1-\nu,1+\nu\}\sum_{i,j}|\partial_{ij}v|^2$ for all $\nu\in(-1,1)$, so the arguments of~\cite{zhu2026factorization} carry over to $\nu\in(-1,\frac12]$ under our assumptions.
\end{remark}

\section{Numerical Experiments} \label{sec:num_results}

Now that we have derived all three methods, we are ready to compare them and analyze their performance numerically. We compare the reconstructions for the LSM, the two DSM indicator functions, and the FM on the same far-field data. After describing the numerical implementation of the methods, we examine the effect of the wavenumber on the resolution, the robustness of the methods with respect to additive noise, the effect of Poisson's ratio $\nu$ on the reconstructions, and the results with multiple obstacles. Furthermore, in Example~5, we compare the results obtained with the methods for the clamped, supported, and free plate boundary conditions before and after contrast enhancement. The objective of this comparison is to show how the final indicator functions behave for different boundary conditions.

\subsection{Numerical Implementation}
First, we describe the discretization of the far-field operator that will be used in the implementation of all methods, since all four indicators are computed from the same data set. The obstacle is illuminated by $N_d$ plane waves and the scattered field is measured at $N_r$ receivers. Both the incident and the observation directions are equispaced on the unit circle:
\begin{equation*}
\begin{aligned}
  d_j&=\big(\cos\tfrac{2\pi j}{N_d},\,\sin\tfrac{2\pi j}{N_d}\big), && j=0,\dots,N_d-1,\\
  \hat x_\ell&=\big(\cos\tfrac{2\pi \ell}{N_r},\,\sin\tfrac{2\pi \ell}{N_r}\big), && \ell=0,\dots,N_r-1.
\end{aligned}
\end{equation*}
Applying the trapezoidal rule at the nodes $d_j$ to the integral \eqref{far-field} that defines the far-field operator $\mathcal{F}$, and evaluating the result at each $\hat{x}_\ell$, we obtain
\begin{equation}
    \mathcal{F}[g_z](\hat{x}_\ell)\approx \frac{2\pi}{N_d}\sum_{j=0}^{N_d-1} u^{\infty}(\hat{x}_\ell,d_j)g_z(d_j). \label{eq:approx_ffop}
\end{equation}

All indicator functions are evaluated at sampling points $z$ on a uniform grid, which is specified in the experimental setup.

For the LSM, the minimizer of the Tikhonov functional \eqref{eq:farfieldeq_regularized} at a fixed sampling point $z$ is the solution of
\begin{equation}
    (\alpha\mathcal{I}+\mathcal{F}^*\mathcal{F}) [ g_z ] = \mathcal{F}^* [\phi_z ], \label{eq:disc_LSM}
\end{equation}
where $\mathcal{I}$ is the identity operator in $L^2(\mathbb{S}^1)$. Using the approximation in \eqref{eq:approx_ffop}, we obtain the matrix $\mathbf F \in \mathbb C^{N_r\times N_d}$ with elements ${\mathbf F}_{\ell j}=(2\pi/N_d)u^{\infty}(\hat{x}_\ell ,d_j)$. Finally, sampling $\phi_z$ at the receivers turns \eqref{eq:disc_LSM} into the $N_d\times N_d$ system
\begin{equation} \label{eq:discrete_LSM}
 (\alpha \mathbf I+\mathbf F^*\mathbf F)\,\mathbf g_z=\mathbf F^*{\boldsymbol \phi}_z,
 \qquad ({\boldsymbol\phi}_z)_\ell=\phi_z(\hat x_\ell),
\end{equation}
for the unknowns $(\mathbf g_z)_j\approx g_z(d_j)$, where $\mathbf{F}^*$ is the conjugate transpose of $\mathbf F$ and $\mathbf I$ is the $N_d\times N_d$ identity matrix.
The LSM indicator \eqref{eq:I-LSM} is then evaluated from $\mathbf g_z$ at all sampling points $z$.

For the DSM, we use that $N_r=N_d$ in all our experiments, so $\hat{x}_j=d_j$ and the vector ${\boldsymbol\phi}_z$ also contains the values of $\phi_z$ at the incident directions. For each sampling point $z$, we first multiply the matrix $\mathbf F$ by the vector ${\boldsymbol\phi}_z$. The indicator function DSM--1 is then computed as $|\langle\boldsymbol\phi_z,\mathbf F\boldsymbol\phi_z\rangle|^{\rho/2}$, while the indicator DSM--2 is $\|\mathbf F\boldsymbol\phi_z\|^{\rho}$, as in \eqref{eq:imaging-functions-DSM}. In all experiments, we use $\rho=2$. Since the contrast enhancement described in \Cref{sec:setup} is invariant under positive powers of the indicator, $\rho$ affects only the unscaled images of Example~5.

For the FM, we form 
\begin{equation*}
    {\mathbf F}_\# := |\mathrm{Re}\,{\mathbf F}| + |\mathrm{Im}\,{\mathbf F}|,
    \qquad
    \mathrm{Re}\,\mathbf A := \tfrac12(\mathbf A+\mathbf A^*),\quad
    \mathrm{Im}\,\mathbf A := \tfrac1{2i}(\mathbf A-\mathbf A^*),
\end{equation*}
where the absolute value of a Hermitian matrix is taken through its eigendecomposition. Let $\mu_j$ be the eigenvalues and $\boldsymbol\psi_j$ be the eigenvectors of the matrix ${\mathbf F}_\#$ with $\mu_1\ge\mu_2\ge\dots\ge0$. The FM indicator is the reciprocal of the discrete Picard series for $\mathrm{Range}({\mathbf F}_\#^{1/2})$,
\begin{equation*}
    \mathcal I_{\mathrm{FM}}(z) \approx \Big( \sum_{j} \frac{|\langle\boldsymbol\phi_z,\boldsymbol\psi_j\rangle|^2}{\mu_j} \Big)^{-1},
\end{equation*}     
with the sum over $\mu_j>10^{-12}\mu_1$ for noise-free data; noise-free reconstructions appear only in Example~1. For noisy data, we use the Tikhonov-filtered series $\sum_j \mu_j|\langle\boldsymbol\phi_z,\boldsymbol\psi_j\rangle|^2/(\mu_j+a)^2$ with $a=0.2\,\delta_{\mathrm{rel}}\,\mu_1$, where $\delta_{\mathrm{rel}}$ is the relative noise level defined below ($a=0.01\,\mu_1$ at $5\%$ noise), since truncation alone does not stabilize the series. The factor $0.2$ was chosen empirically.

The system \eqref{eq:discrete_LSM} depends on $z$ only through its right-hand side, and, for noisy data, through the regularization parameter $\alpha$. Since the singular value decomposition of $\mathbf F$ depends on neither of them, we compute it once and reuse it for every sampling point and every value of $\alpha$. The decomposition costs $\mathcal{O}(N_rN_dp)$, with $p:=\min(N_r,N_d)$. Evaluating $\mathbf g_z$ costs $\mathcal{O}\big((N_r+N_d)p\big)=\mathcal{O}(N_rN_d)$ per sampling point. Each step of Morozov's discrepancy principle (explained below) costs $\mathcal{O}(p)$ per point, so, for $N_g$ sampling points and $n_b$ bisection steps, the overall cost of the LSM is $\mathcal{O}\big(\min(N_dN_r^2,\;N_rN_d^2)\big)+\mathcal{O}(N_gN_rN_d)+\mathcal{O}(N_gn_bp)$. The last term is of lower order whenever $n_b<p$, which is the case for all our experiments.

The DSM indicator functions \eqref{eq:imaging-functions-DSM} are evaluated by calculating the product $\mathbf F\boldsymbol\phi_z$ for each sampling point, with a total cost of $\mathcal{O}(N_gN_rN_d)$. 

The FM requires $N_r=N_d$ and the eigendecompositions of $\mathrm{Re}\,{\mathbf F}$, $\mathrm{Im}\,{\mathbf F}$, and ${ \mathbf F}_\#$, each costing $\mathcal{O}(N_d^3)$. Evaluating the series costs $\mathcal{O}(N_d^2)$ per sampling point. The total cost is $\mathcal{O}(N_d^3)+\mathcal{O}(N_gN_d^2)$.

When $N_r=N_d$, the three methods cost
\[
\text{LSM, FM: } \mathcal{O}(N_d^3)+\mathcal{O}(N_gN_d^2), \qquad \text{DSM: } \mathcal{O}(N_gN_d^2).
\]

When $N_g\gg N_d$, as in our experiments, the one-time factorizations are negligible compared with the per-point work, and all three methods are dominated by the $\mathcal{O}(N_gN_d^2)$ term. The practical advantage of the DSM is its simplicity of implementation: it requires no factorization or regularization parameter.

\subsection{Experimental Setup} \label{sec:setup}
\begin{figure}[!tbp]
\centering
\begin{subfigure}[b]{0.3\linewidth}\centering\includegraphics[width=\linewidth]{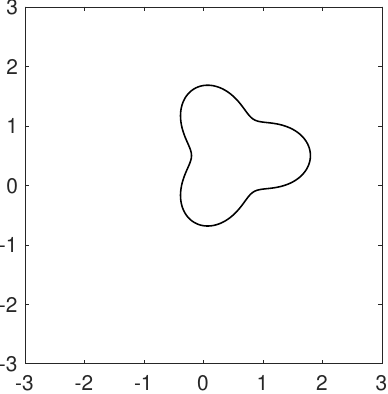}\caption*{\scriptsize 3-arms}\end{subfigure}
\begin{subfigure}[b]{0.3\linewidth}\centering\includegraphics[width=\linewidth]{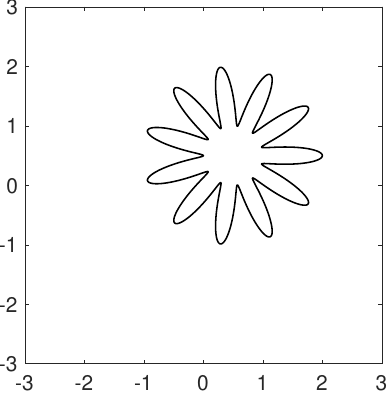}\caption*{\scriptsize 11-arms}\end{subfigure}
\begin{subfigure}[b]{0.3\linewidth}\centering\includegraphics[width=\linewidth]{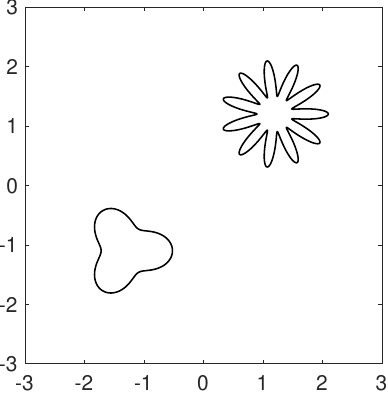}\caption*{\scriptsize Multiple obstacles}\end{subfigure}
\caption{Obstacles used in the numerical experiments.}
\label{fig:geometry}
\end{figure}

For our experimental setup, we use two obstacle shapes, both of the form
\begin{equation*}
    \gamma(t) = c + s\,\big(1+r\cos(n t)\big)(\cos t,\sin t), \quad t\in[0,2\pi):
\end{equation*}
an obstacle with $n=3$, $r=0.3$, which we call the 3-arms obstacle, and an obstacle with $n=11$, $r=0.5$, which we call the 11-arms obstacle, both with $s=1$ and center $c=(0.5,0.5)$ in Examples~1, 2, 3, and 5. In Example~4, the multiple obstacle configuration uses the 3-arms and 11-arms shapes scaled by $s=0.6$ and centered at $(-1.3,-1.1)$ and $(1.2,1.2)$, respectively. The obstacles are shown in \Cref{fig:geometry}.  

Since Poisson's ratio enters the boundary conditions of the free and simply supported plates, we fix it for all experiments, except Example~3, where we study the dependence of the reconstruction on Poisson's ratio. Outside of Example~3, we use $\nu=0.3$, a representative value for ice and steel. In Example~3, we consider three values in the physically admissible range $-1<\nu\le\frac12$: $\nu=0.5$, the incompressible limit, approached by rubber; $\nu=0$, approximately cork; and $\nu=-0.5$, typical of auxetic materials. Only $\nu=0$ lies in the range $[0,\frac12)$ for which the forward problem is known to be well posed~\cite{biwellposed}. The values $\nu=\pm0.5$ test the methods beyond the existing well-posedness theory.

In Examples~1 and~5, we generate data using incident plane waves at wavenumber $k=5\pi$ with $N_d=256$ incident directions and at wavenumber $k=20\pi$ with $N_d=1024$ incident directions. In all other examples, we use data generated by incident plane waves at wavenumber $k=5\pi$ with $N_d=256$ incident directions. In all examples, we use full-aperture data, and set the number of receivers equal to the number of incident directions, i.e., $N_r=N_d$.  

We simulate the far-field data with the boundary-integral-equation-based solvers in the MATLAB package \texttt{chunkIE}~\cite{chunkIE}. For the free plate simulations, we use the integral formulation of \Cref{sec:free_IE}, which goes back to~\cite{farkas,nekrasov2025boundary}, while for the clamped and simply supported plate simulations of Example~5, we use the formulations in~\cite{farkas,nekrasov2025boundary,borges2026supported}. In every case, the package partitions the boundary into 16th order Gauss--Legendre panels and the integral equation is discretized using a Nystr\"om method, in which the kernels are integrated using generalized Gaussian quadratures. The number of panels was chosen so that each panel is roughly a wavelength across and so that the geometry is resolved to a prescribed tolerance. The resulting dense linear system is solved with a direct solver for all incident waves simultaneously. The far-field patterns are computed by applying Gauss--Legendre quadrature on the same panels where the boundary densities were calculated.

To assess the accuracy of the forward solver, we use an analytic solution test. For each obstacle, we place a point source in the center of the obstacle, solve the integral equation with the boundary data generated by the source, and evaluate the computed field at a collection of target points outside the obstacle, where the exact solution is the field generated by the point source. In \Cref{tab:disc}, we present, for all the data computed using $\nu=0.3$, the number of discretization points $N$ and the maximum absolute error at the targets normalized by the maximum value of the solution at the targets. In all cases, the relative error is below $10^{-6}$. For the Poisson ratios $\nu=-0.5$, $0$ and $0.5$ used in Example~3, the same test for the free 3-arms obstacle at $k=5\pi$ gives errors of the same order as those reported in~\Cref{tab:disc}.

\begin{table}[ht]
    \centering    
    \caption{Number of boundary discretization nodes $N$ and the maximum error at a collection of points, normalized by the maximum of the field at the same points, for each obstacle, wavenumber, and boundary condition. A dash indicates a configuration that was not used in our experiments.} 
    \label{tab:disc}
    \begin{tabular}{|c|c|c|c|c|c|}
        \hline
        Domain & $k$ & $N$ & Clamped & Supported & Free \\
        \hline \hline
        
        \multirow{2}{*}{3-arms} 
            & $5\pi$  & 384  & 2.25e-09 & 2.72e-08  & 1.13e-08  \\ \cline{2-6}
            & $20\pi$ & 1600 &  5.69e-09 & 7.81e-10  &  2.29e-07      \\ \hline
        
        \multirow{2}{*}{11-arms} 
            & $5\pi$  & 5408 & --- & --- &  4.80e-08  \\ \cline{2-6}
            & $20\pi$ &  6464  & ---  & --- & 1.04e-08  \\ \hline

        Multiple 
            & $5\pi$  & 5664 & --- & --- &  2.57e-07 \\ \hline
                
    \end{tabular} 
        
\end{table}

Example~1 uses noise-free data, so that the noise does not mask the effect of the wavenumber on the resolution of the fine features of the reconstructions. In all other examples, to model measurement error, we perturb the simulated data using additive noise
\begin{equation*}
    \mathbf F^\delta = \mathbf F + \delta_{\mathrm{rel}}\,\|\mathbf F\|_2\,\frac{\mathbf E}{\|\mathbf E\|_2},
\end{equation*}
where $\mathbf E$ has independent standard complex Gaussian entries (fixed random seed), so that $\delta=\delta_{\mathrm{rel}}\|\mathbf F\|_2$; ``$5\%$ noise'' means $\delta_{\mathrm{rel}}=0.05$ in the spectral norm. In Examples~3--5, we use $\delta_{\mathrm{rel}}=0.05$, while in Example~2 we use $\delta_{\mathrm{rel}}=0.05$, $0.5$, and $1$.

Regarding regularization, for noise-free data we use the fixed value $\alpha = 10^{-8}\|\mathbf F\|_2^2$ in the LSM. For noisy data $\mathbf F^\delta$ with noise level $\delta = \|\mathbf F^\delta - \mathbf F\|_2$, the parameter is chosen at each sampling point by Morozov's discrepancy principle, using the exact noise level $\delta$: $\alpha(z)$ is the unique solution of
\begin{equation*}
    \|\mathbf F^\delta \mathbf g_z^{\alpha} - \boldsymbol\phi_z\| = \delta\,\|\mathbf g_z^{\alpha}\|,
\end{equation*}
where $\mathbf g_z^{\alpha}$ is the solution of~\eqref{eq:discrete_LSM} using $\mathbf F^\delta$ instead of $\mathbf F$. With the singular value decomposition of $\mathbf F^\delta$, both norms are sums over the singular values and the left-hand side minus the right-hand side is increasing in $\alpha$, so $\alpha(z)$ is computed by bisection on $\log\alpha$ for all sampling points at once, at negligible extra cost. The root exists and is unique: the left-hand side increases from $0$ to $\|\boldsymbol\phi_z\|$ and the right-hand side decreases from $\delta\|(\mathbf F^\delta)^{-1}\boldsymbol\phi_z\|$ to $0$ as $\alpha$ runs from $0$ to $\infty$, because $\mathbf F^\delta$ is nonsingular in all our experiments. We search $\alpha\in[10^{-16},10^{4}]\,\|\mathbf F^\delta\|_2^2$ with $60$ bisection steps; in all experiments, including $100\%$ noise, the root lies in the interior of this interval.

Finally, we calculate the indicator functions on a uniform $300\times300$ grid on $[-3,3]^2$, with spacing approximately $0.02$, i.e., five points per wavelength at $k=20\pi$ and twenty at $k=5\pi$. All indicators (LSM, DSM--1, DSM--2, and FM) are displayed on a logarithmic scale. Except in \Cref{fig:ex5-5pi-raw} and \Cref{fig:ex5-20pi-raw}, which show only the logarithm of the indicator, we take the logarithm of the indicator, rescale it affinely to $[0,1]$\footnote{We use the 99th percentile of the values on the sampling grid as the top of the color scale and clip larger values, so that a few isolated large values do not set the scale.}, and raise the result to the power $10$, following the use of a resolution parameter in~\cite{HLL-biharmonic}. This display exponent is distinct from the exponent $\rho$ in~\eqref{eq:imaging-functions-DSM}. Because this transformation strongly enhances contrast, we complement the images with a quantitative contrast measure in Example~5. In every image, the true boundary $\partial D$ is superimposed in red.

\subsection{Example~1 -- Resolution}

\begin{figure}[!tbp]
\centering
\includegraphics[width=\linewidth]{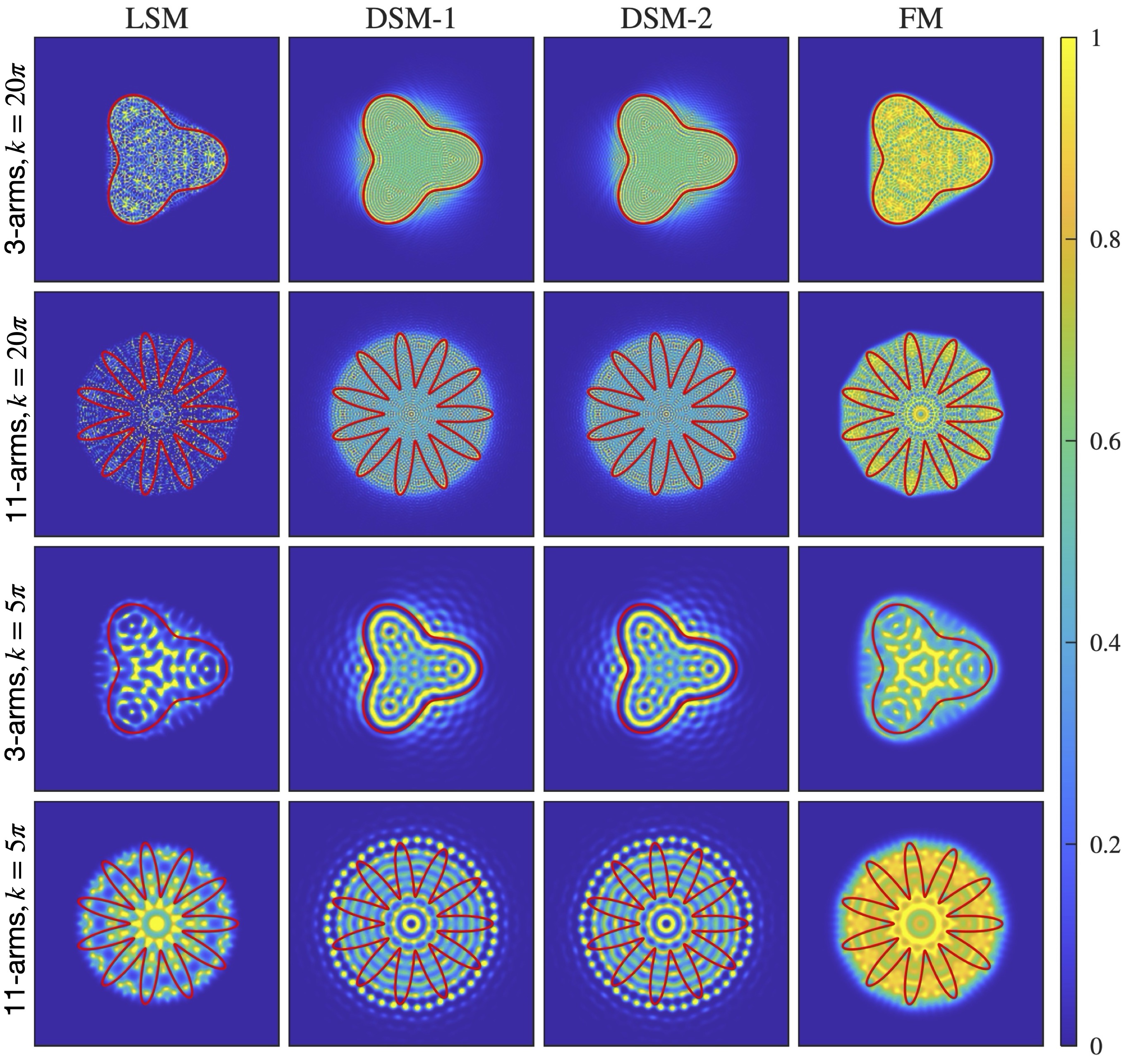}
\caption{Example~1: noise-free reconstructions of the 3-arms and 11-arms obstacles at $k=20\pi$ ($N_d=1024$, top two rows) and $k=5\pi$ ($N_d=256$, bottom two rows).}
\label{fig:ex1}
\end{figure}

We compare reconstructions using noise-free data at wavenumber $k=20\pi$ (wavelength $\lambda=0.1$) and wavenumber $k=5\pi$ ($\lambda=0.4$). The objective is to show improvement in reconstruction resolution as the wavenumber increases. The results are shown in \Cref{fig:ex1}. For all methods, the resolution improves with increasing wavenumber. At $k=5\pi$, the LSM and FM reconstructions are very similar. At $k=20\pi$, both outline the obstacles, but the FM fills the interior more uniformly, while the LSM interior shows lower values. Also, the DSM produces more artifacts between the arms of the 3-arms obstacle than the FM and LSM. At $k=5\pi$, all methods struggle to recover the cavities between the arms of the 11-arms obstacle, as expected, since the cavities are narrower than the wavelength over most of their depth. At $k=20\pi$, despite the smaller wavelength, the methods still fail to recover the cavities. The cavities are deep and poorly illuminated, so we expect the information about their interior to be carried by small eigenvalues of the far-field operator, corresponding to modes that couple only weakly to the far field.

\subsection{Example~2 -- Robustness to Noise}
\begin{figure}[!tbp]
\centering
\includegraphics[width=\linewidth]{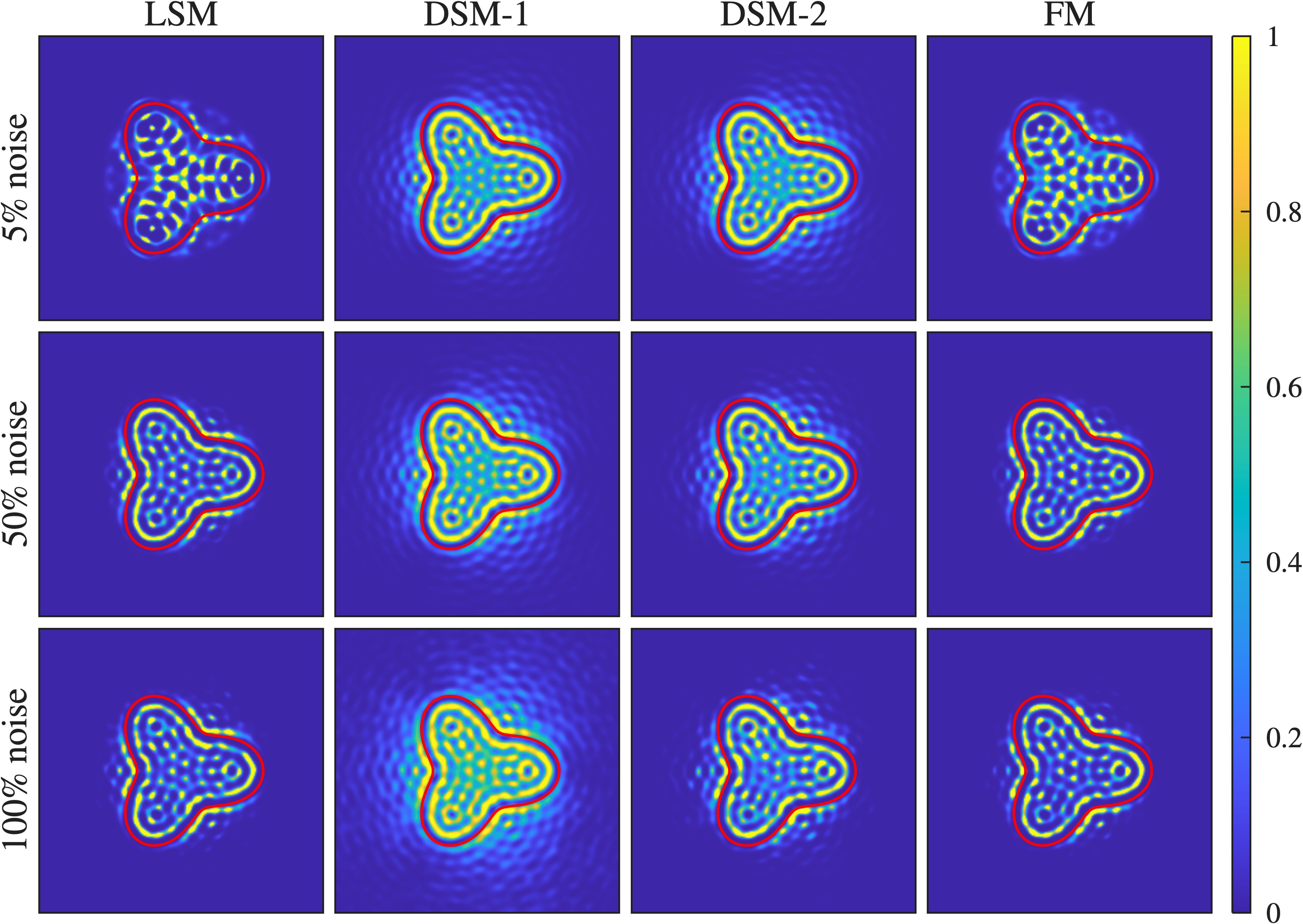}
\caption{Example~2: 3-arms reconstruction at $k=5\pi$ with $5\%$ (top row), $50\%$ (middle row), and $100\%$ (bottom row) additive noise.} 
\label{fig:ex2}
\end{figure}

In this example, we use the sampling methods to recover the 3-arms obstacle using data at wavenumber $k=5\pi$ with varying additive noise of $5\%$, $50\%$, and $100\%$. The results are shown in \Cref{fig:ex2}. Overall, the LSM and the FM are more robust to noise than the DSM; of the two DSM indicators, DSM--2 degrades less than DSM--1 as the noise increases. All methods produce some artifacts between the arms of the 3-arms obstacle, though the artifacts are more pronounced in the DSM reconstructions. Note that the LSM and FM are regularized with parameters that adapt to the noise level, whereas the DSM is not regularized, which contributes to the greater robustness of the LSM and FM. This adaptation also explains why the LSM and FM images at 5\% noise show more interior oscillations than those at 50\% and 100\% noise. The regularization parameters are small at low noise; consequently, more of the oscillatory modes are retained, while the stronger regularization at higher noise smooths the interior.

\subsection{Example~3 -- Dependence on Poisson's Ratio}
\begin{figure}[!tbp]
\centering
\includegraphics[width=\linewidth]{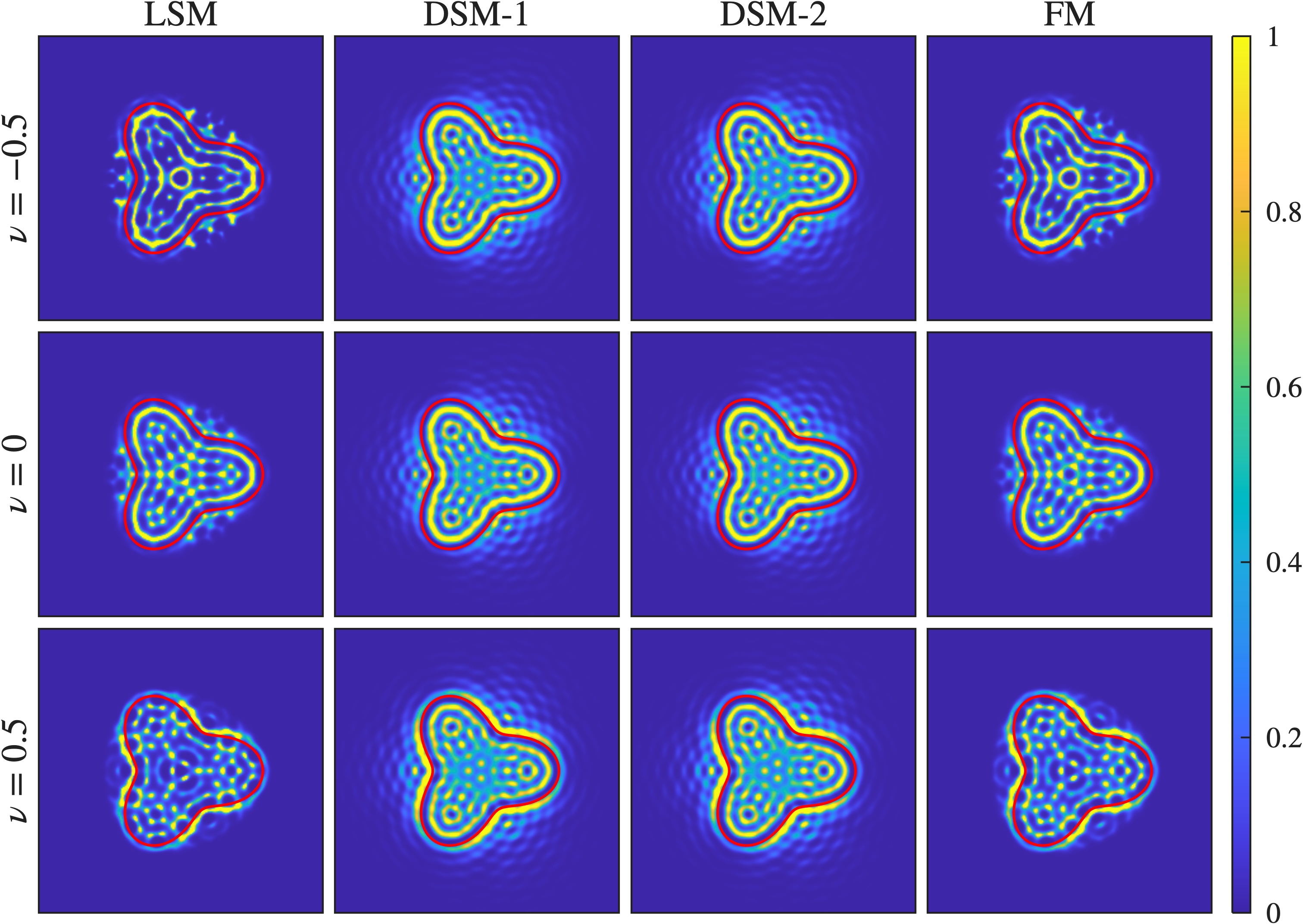}
\caption{Example~3: 3-arms reconstruction at $k=5\pi$ with $5\%$ noise for $\nu=-0.5$ (top row), $0$ (middle row), and $0.5$ (bottom row).}
\label{fig:ex3}
\end{figure}

We compare reconstructions of the 3-arms obstacle for different values of Poisson's ratio using data at wavenumber $k=5\pi$ with $5\%$ additive noise. The results for $\nu=-0.5$, $0$, and $0.5$ are shown in \Cref{fig:ex3}. Since $\nu$ enters the free plate boundary conditions, it affects the data. There is no visible difference in the DSM indicator functions across the different Poisson's ratios. For both LSM and FM, we observe that the artifacts between the arms become less pronounced as $\nu$ increases. These observations rely on the contrast-enhanced display, so they should be regarded as qualitative.

\subsection{Example~4 -- Multiple Well-Separated Obstacles}
\begin{figure}[!tbp]
\centering
\includegraphics[width=\linewidth]{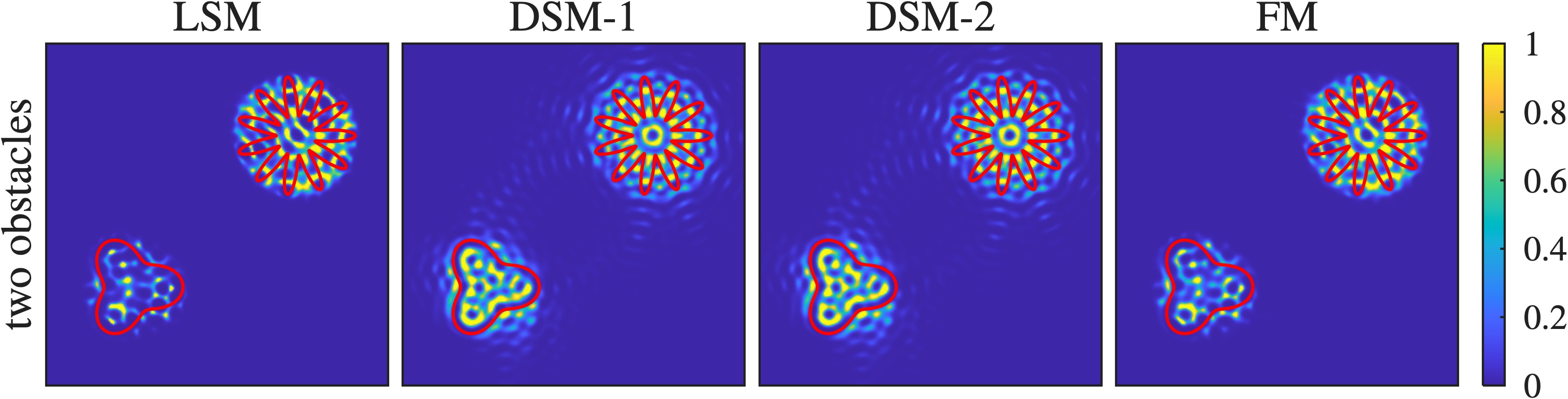}
\caption{Example~4: reconstruction of multiple obstacles using data at $k=5\pi$ with $5\%$ noise.}
\label{fig:ex4}
\end{figure}

We recover the configuration of multiple obstacles using data at $k=5\pi$ with $5\%$ additive noise. The results are shown in \Cref{fig:ex4}. The methods accurately locate each obstacle. The FM and LSM produce better reconstructions of the 3-arms obstacle with few artifacts between the arms. The 11-arms obstacle is recovered with similar quality by all methods. The reconstructions resemble its convex hull, with the cavities between the arms filled in. The DSM images show more artifacts, particularly near the obstacles and between them.

\subsection{Example~5 -- Clamped vs. Simply Supported vs. Free Plate}
\begin{figure}[!tbp]
\centering
\includegraphics[width=\linewidth]{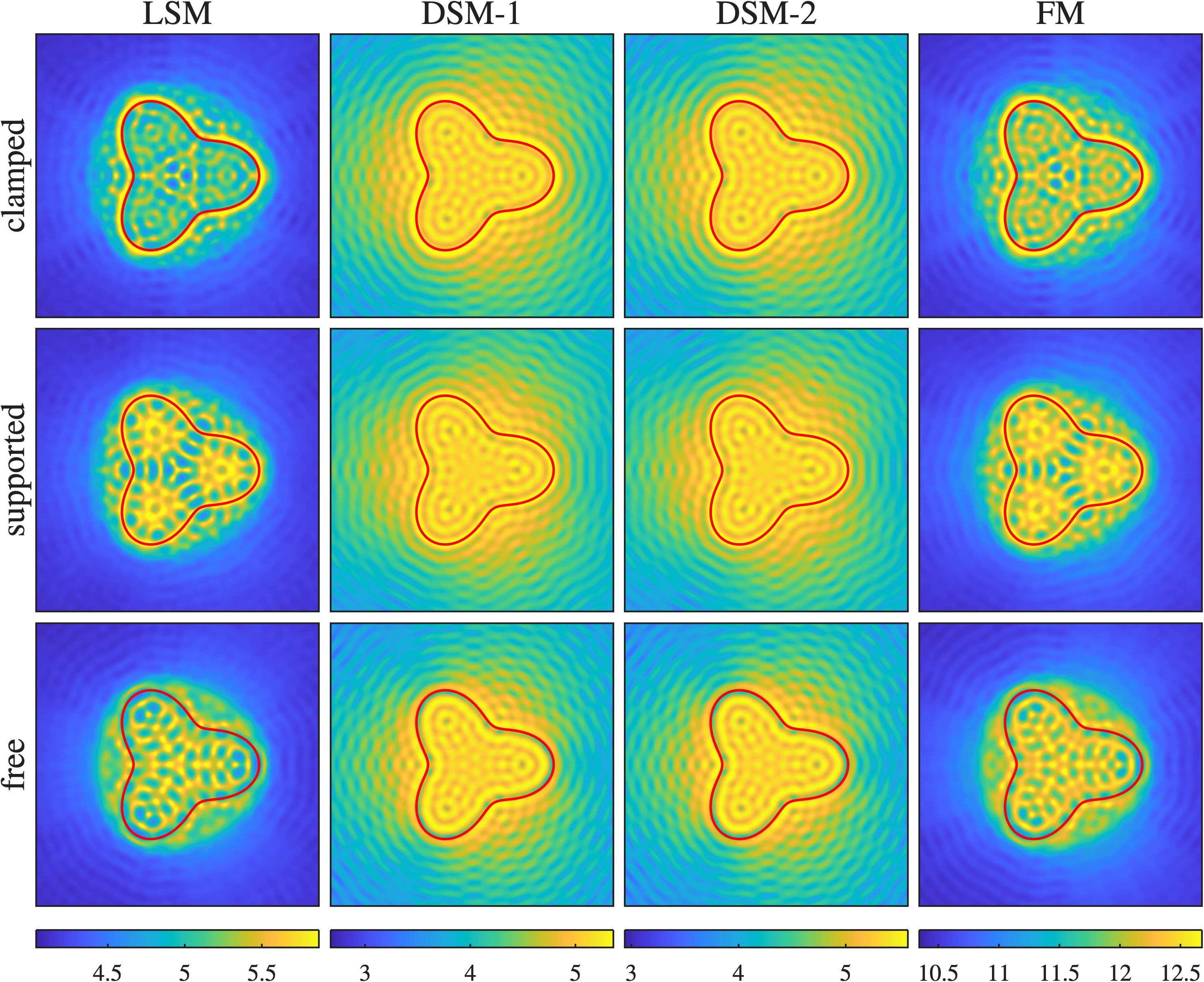}
\caption{Example~5: logarithm of the indicator functions (without the affine rescaling and display exponent) for the 3-arms obstacle with clamped, simply supported, and free plates, using data at $k=5\pi$ with $5\%$ noise.}
\label{fig:ex5-5pi-raw}
\end{figure}

\begin{figure}[!tbp]
\centering
\includegraphics[width=\linewidth]{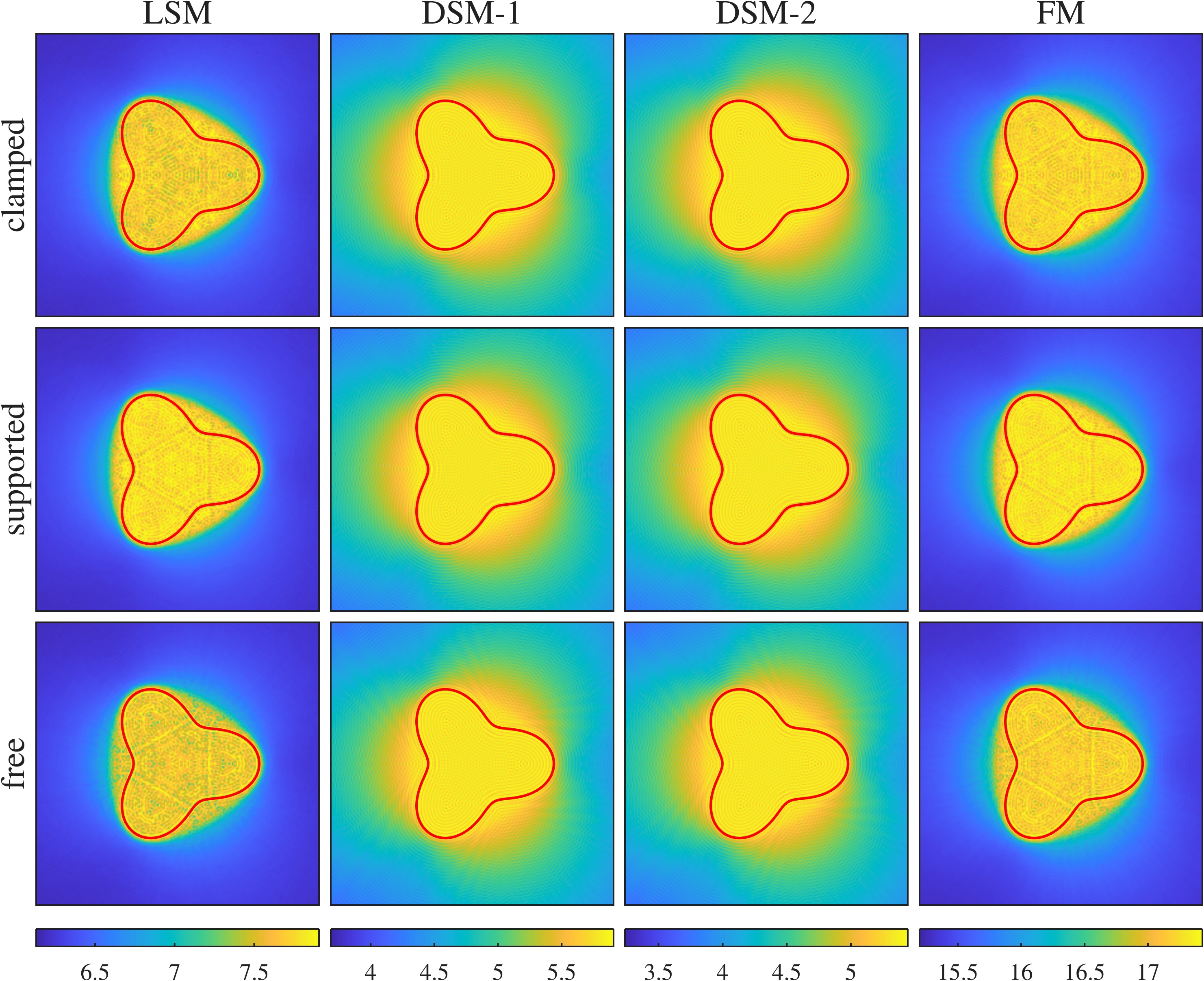}
\caption{Example~5: logarithm of the indicator functions (without the affine rescaling and display exponent) for the 3-arms obstacle with clamped, simply supported, and free plates, using data at $k=20\pi$ with $5\%$ noise.}
\label{fig:ex5-20pi-raw}
\end{figure}

\begin{figure}[!tbp]
\centering
\includegraphics[width=\linewidth]{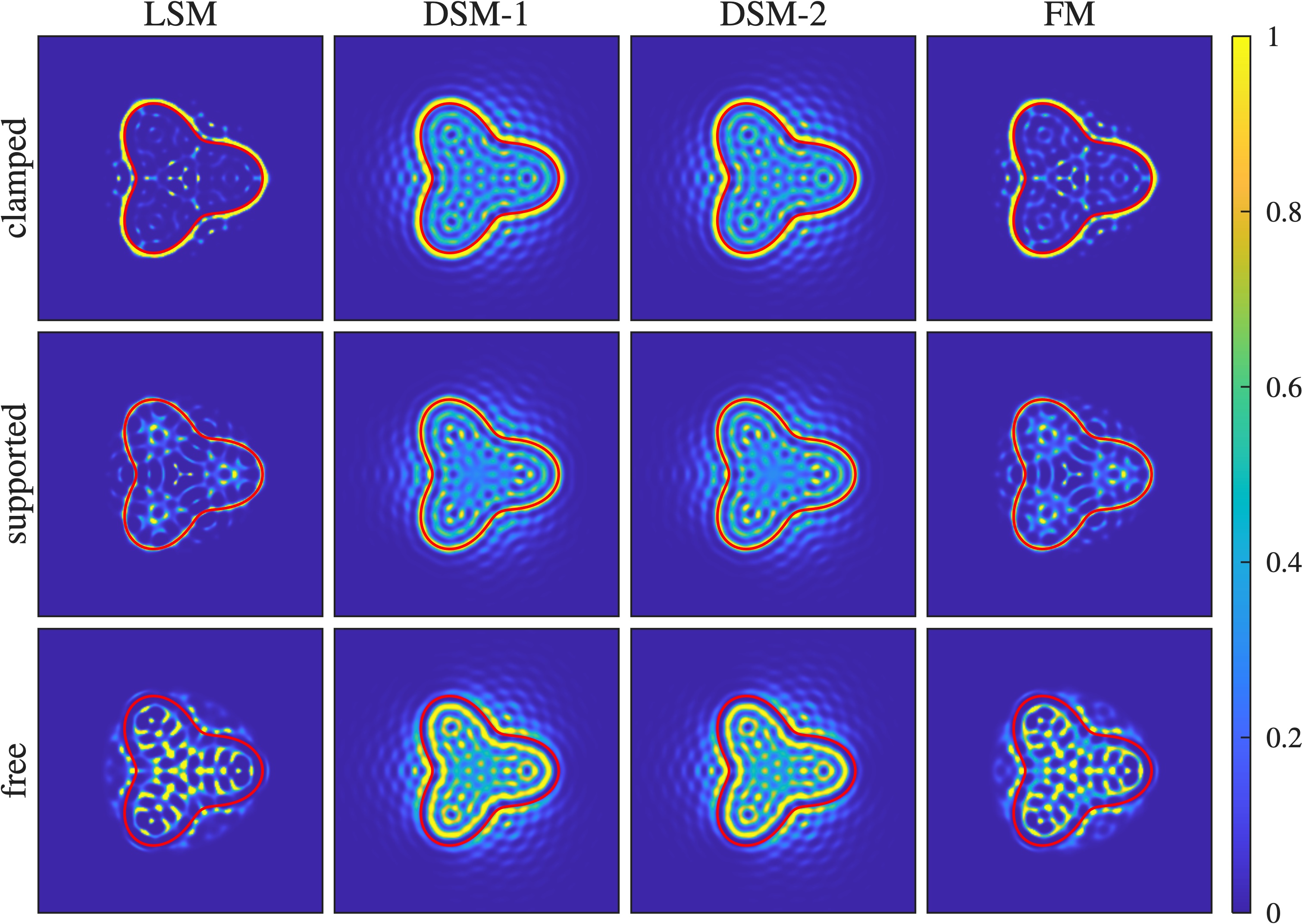}
\caption{Example~5: reconstructions of the 3-arms obstacle after contrast enhancement with display exponent $10$ for the clamped, simply supported, and free plates, using data at $k=5\pi$ with $5\%$ noise.}
\label{fig:ex5-5pi-rho}
\end{figure}

\begin{figure}[!tbp]
\centering
\includegraphics[width=\linewidth]{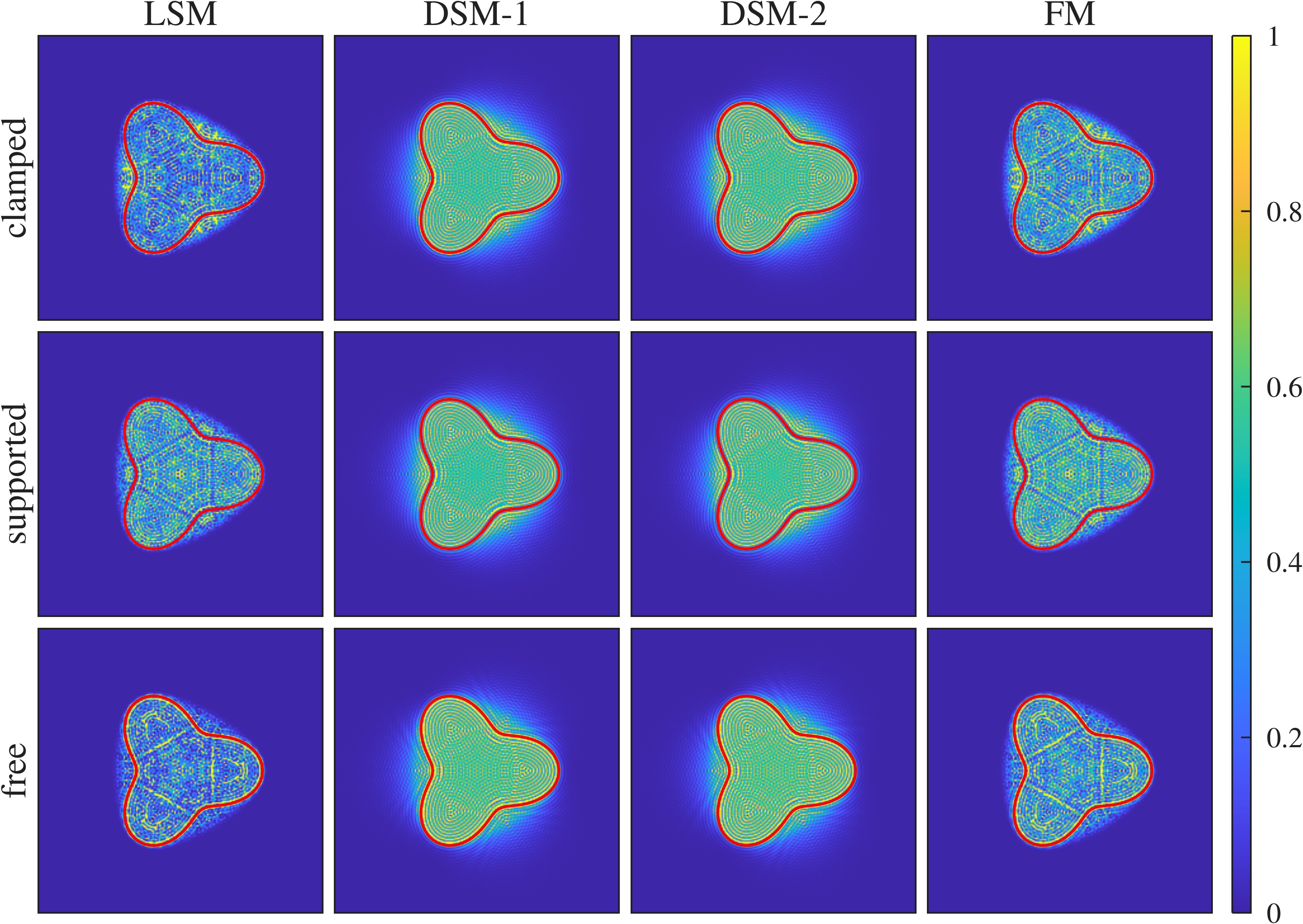}
\caption{Example~5: reconstructions of the 3-arms obstacle after contrast enhancement with display exponent $10$ for the clamped, simply supported, and free plates, using data at $k=20\pi$ with $5\%$ noise.}
\label{fig:ex5-20pi-rho}
\end{figure}

\begin{figure}[!tbp]
\centering
\begin{subfigure}[b]{0.49\linewidth}\centering\includegraphics[width=\linewidth]{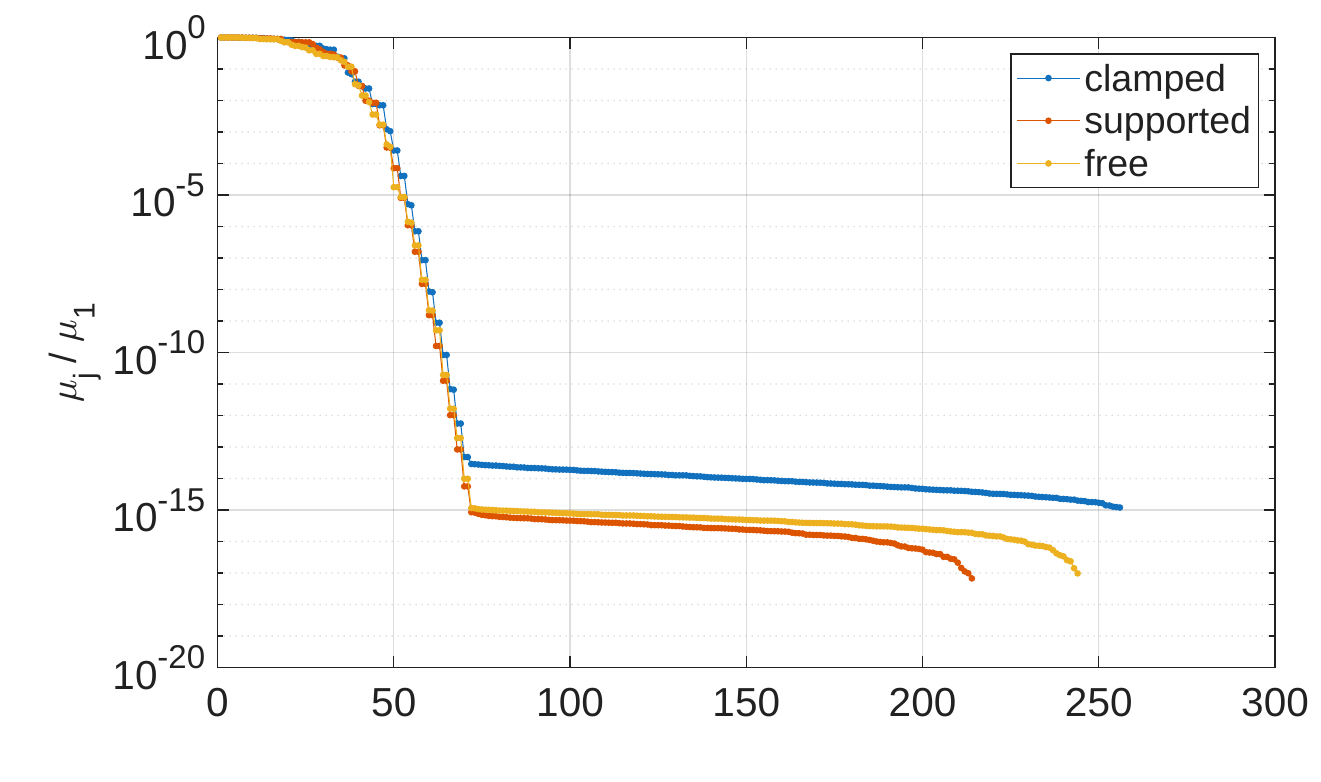}\caption*{\scriptsize all $N_d$ eigenvalues, normalized by $\mu_1$ for $k=5\pi$}\end{subfigure}\hfill
\begin{subfigure}[b]{0.49\linewidth}\centering\includegraphics[width=\linewidth]{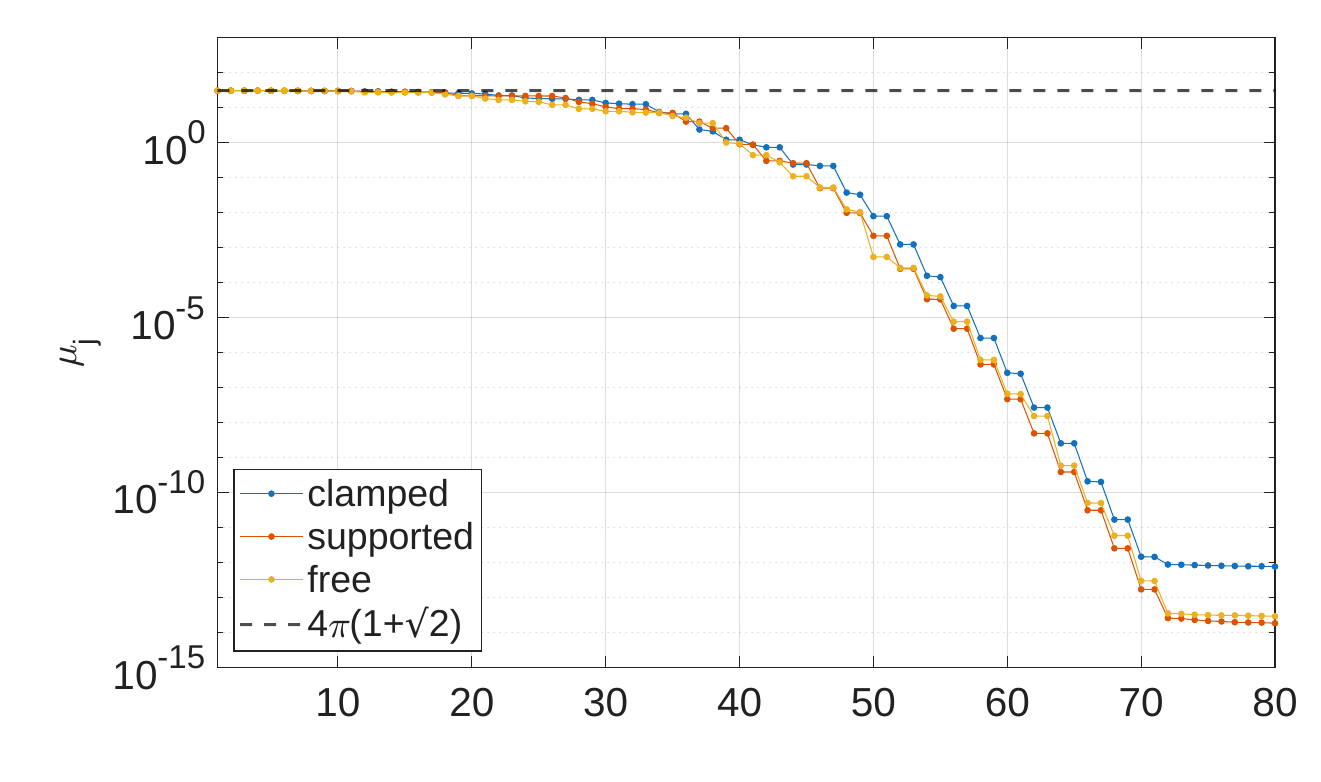}\caption*{\scriptsize leading eigenvalues for $k=5\pi$}\end{subfigure}
\begin{subfigure}[b]{0.49\linewidth}\centering\includegraphics[width=\linewidth]{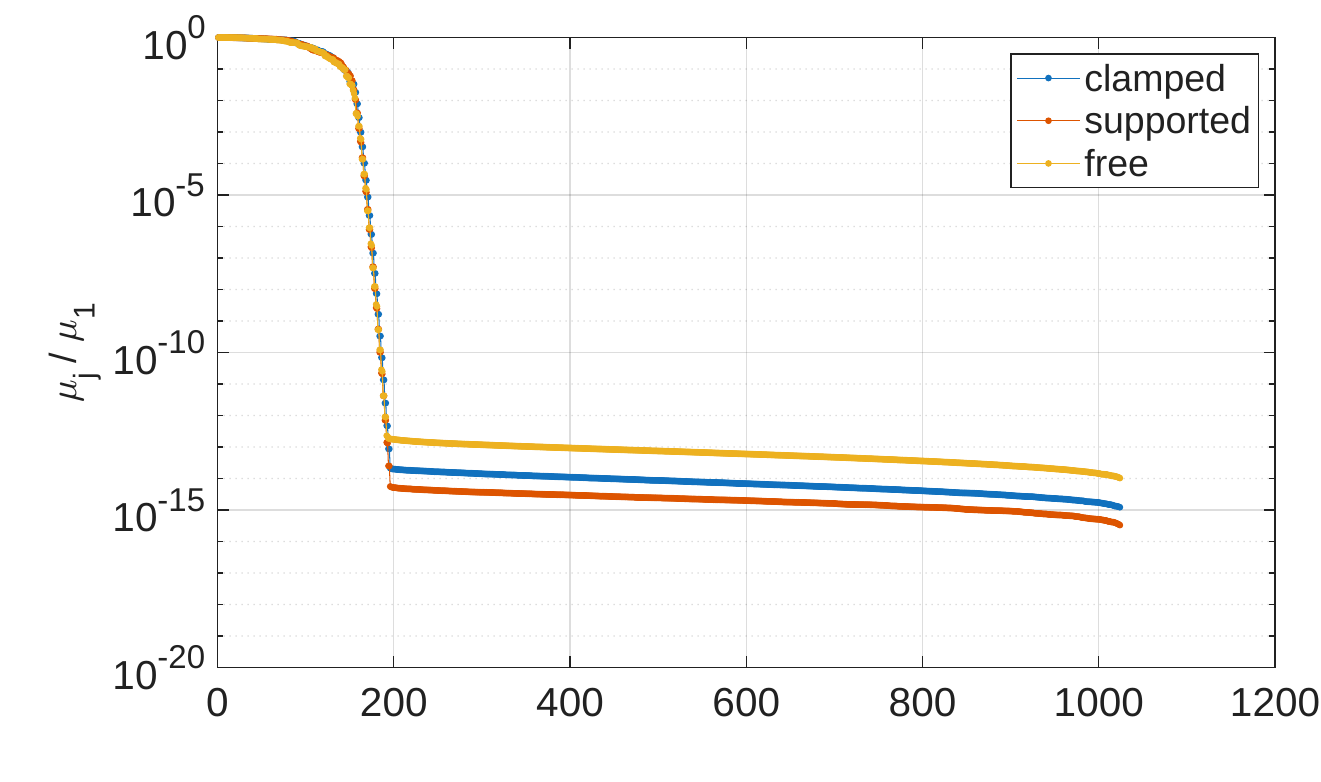}\caption*{\scriptsize all $N_d$ eigenvalues, normalized by $\mu_1$ for $k=20\pi$}\end{subfigure}\hfill
\begin{subfigure}[b]{0.49\linewidth}\centering\includegraphics[width=\linewidth]{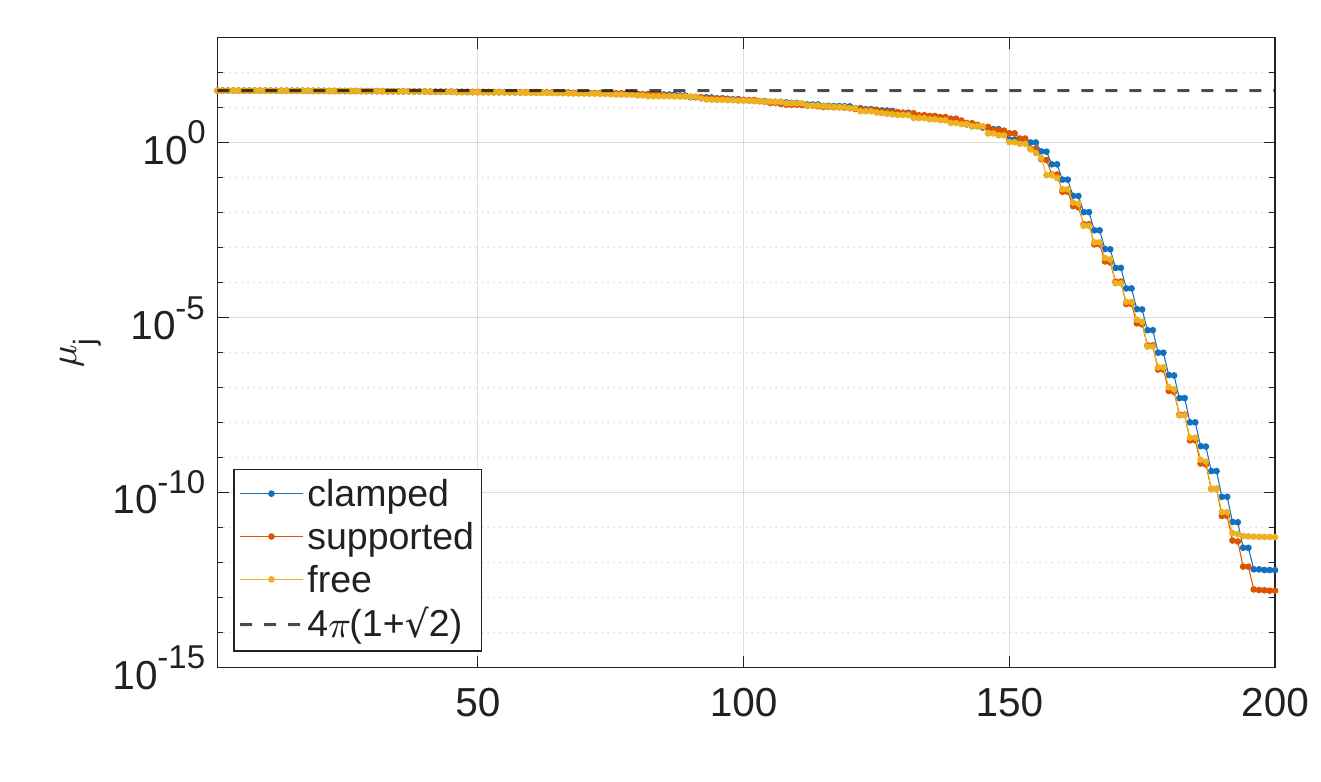}\caption*{\scriptsize leading eigenvalues for $k=20\pi$}\end{subfigure}
\caption{Example~5: eigenvalues of ${\mathbf F}_\#$ for the three boundary conditions for $k=5\pi$ (top row) and $k=20\pi$ (bottom row).}
\label{fig:ex5-eig}
\end{figure}

In this example, we compare the reconstructions obtained by the sampling methods when the obstacles have different boundary conditions: clamped, simply supported, and free plate boundary conditions. Sampling methods for the clamped plate were studied in~\cite{HLL-biharmonic,harris2026sampling,zhu2025direct,zhu2026factorization}, for the simply supported plate in~\cite{borges2026supported,harris2026transformation}, and for the free plate in \cite{zhu2025direct,zhu2026factorization,bourgeois2020linear}. We reconstruct the 3-arms obstacle, using data at $k=5\pi$ and $k=20\pi$, with $5\%$ additive noise and $\nu=0.3$; note that $\nu$ does not enter the clamped boundary conditions. \Cref{fig:ex5-5pi-raw} and \Cref{fig:ex5-20pi-raw} show the logarithm of the indicator functions, without the affine rescaling and display exponent described in the experimental setup, for $k=5\pi$ and $20\pi$, respectively. The rescaled images are shown in \Cref{fig:ex5-5pi-rho} and \Cref{fig:ex5-20pi-rho} for $k=5\pi$ and $20\pi$, respectively. We also compare, in \Cref{fig:ex5-eig}, the eigenvalue decay of ${\mathbf F}_\#$ for the three boundary conditions, computed from noise-free data at both wavenumbers.

For both wavenumbers, all four indicators locate the obstacle for each boundary condition, and the DSM--1 and DSM--2 images are similar across the three plates; for the free plate they show a thin band of low values just inside the lower part of $\partial D$. The main differences appear in the LSM and the FM: for the free plate both indicators show less contrast between the interior of the obstacle and the background, whereas the clamped and simply supported reconstructions are close to each other. To quantify this at $k=5\pi$, we measure the contrast of an indicator as the difference between its mean value inside $D$ and its mean value outside a band of width $0.15$ around $\partial D$, relative to the range of the indicator, computed on the same logarithmic scale as in~\Cref{fig:ex5-5pi-raw}. The LSM contrast is $0.45$ (clamped), $0.45$ (simply supported) and $0.34$ (free); for the FM it is $0.75$, $0.79$ and $0.69$, and for both DSM indicators it is $0.41$--$0.44$ in all three cases. Thus, before the affine rescaling and display exponent, the free plate gives the weakest LSM and FM reconstructions, while we do not observe a clear ordering between the clamped and simply supported plates. The images at $k=20\pi$ in \Cref{fig:ex5-20pi-raw} show the same qualitative behavior. After the affine rescaling and the display exponent $10$, the background is suppressed for every method and boundary condition. At $k=20\pi$ the three plates give very similar images, while at $k=5\pi$ the free plate shows more interior structure in the LSM and FM.

\Cref{fig:ex5-eig} compares the eigenvalues $\mu_j$ of ${\mathbf F}_\#$ for noise-free data at $k=5\pi$ (top row) and $k=20\pi$ (bottom row). By \cite[Theorem~3.3(c)]{zhu2026factorization}, the operator
$\mathcal{I}+\frac{i}{4\pi}\mathcal{F}$ is unitary for the clamped and free plates. The same holds for the simply supported plate, since the proof in~\cite{zhu2026factorization} uses the boundary condition only through the vanishing of the boundary terms in Green's identity~\eqref{eq:IBP}, which also vanish when $u=0$ and $M[u]=0$ on $\partial D$. In particular, $\mathcal{F}$ is normal and its eigenvalues lie on the circle centered at $4\pi i$ with radius $4\pi$, independent of $k$ and of the boundary condition. Writing these eigenvalues as $\lambda=4\pi i(1-e^{i\theta})$, the eigenvalues of $\mathcal{F}_\#$ are $4\pi(|\sin\theta|+1-\cos\theta)$, so the largest eigenvalue satisfies $\mu_1\le 4\pi (1+\sqrt2) \approx 30.34$. The unitarity fixes the circle but not the positions of the eigenvalues on it, so the spectrum is determined by how fast the eigenvalues accumulate at the origin. 

In both cases, the three spectra have the same shape: a plateau followed by a rapid decay. A Herglotz wave function with density $e^{in\phi}$ behaves like $J_n(k|x|)$, which is of order one on the obstacle when $|n| < kR$ and
exponentially small when $|n|>kR$, where $R$ is the radius of the smallest
disk containing $D$. Thus, the number of modes that are of order 1 on the obstacle scales roughly like $2kR$. For $R=1.3$ and  $k = 5 \pi$ or $ k = 20\pi$, we therefore expect roughly $2kR\approx 41$ or $163$ modes, respectively. This is consistent with the plateau observed in Figure \ref{fig:ex5-eig}, where there are about 37 normalized eigenvalues $\mu_j/\mu_1$ above $10^{-1}$ for $k=5\pi$ and about $145$ normalized eigenvalues for $k=20\pi$. The remaining fields are small on the boundary of the obstacle, and the remaining eigenvalues decay rapidly in $j$. Finally, the eigenvalues level off at a numerical floor that we attribute to round-off, and the different floor levels are related to the conditioning of different integral equations and cancellations when computing the far-fields.

\section{Conclusions} \label{sec:conclusions}
We studied the linear sampling method (LSM), the direct sampling method (DSM) and the factorization method (FM) for the inverse scattering problem for cavities with free plate boundary conditions. First, we proved far-field reciprocity for the free plate. For the LSM we proved exterior blow-up of the regularized densities; for the DSM we derived decay estimates for both indicators away from the cavity directly from the factorizations of the far-field operator, and for the FM, we restated the range characterization of
\cite{zhu2026factorization} in our framework and extended it to $\nu\in(-1,1/2]$ under our well-posedness assumption. 

The numerical experiments with the free plate data show that the resolution of all methods improves with wavenumber, though deep cavities are not recovered even at $k=20\pi$. The LSM and FM are more robust to noise than the DSM, in part because their regularization adapts to the noise level. In the contrast-enhanced images, the artifacts in the LSM and FM decrease with increasing Poisson's ratio, while the DSM reconstructions remain very similar. All methods are able to locate well-separated obstacles. We also performed an experiment comparing the reconstruction of the same obstacle with the same parameters but with three different boundary conditions: clamped, simply supported, and free. Before contrast enhancement, the free plate data give the weakest LSM and FM images, while the DSM images are similar across the different boundary conditions. The leading eigenvalues of ${\mathcal F}_\#$ are close for the three boundary conditions and are below the bound $4\pi(1+\sqrt{2})$. 

Overall, sampling methods reliably recover the position and general shape of the obstacle but do not resolve fine details such as narrow cavities. A possible future direction of work is to use these methods as a source for the initial guess for optimization-based methods, as in the Helmholtz case~\cite{BaoHouLi2007}. Another direction would be to use neural networks to develop heuristics to obtain boundary parameters and compare the results with the sampling methods as in~\cite{zhou2023neural}. 

\section*{Acknowledgments}
The authors thank Jeremy Hoskins for generous and insightful discussions.

\section*{Data availability statement}
Data and code supporting the findings of this study are available upon request from the authors.

\bibliography{bib_file}

\end{document}